\documentclass{article}%
\usepackage{amsfonts}
\usepackage{amsmath}%
\usepackage{amssymb}%
\usepackage{graphicx}
\usepackage{enumitem}

\numberwithin{equation}{section}

\providecommand{\U}[1]{\protect\rule{.1in}{.1in}}
\newtheorem{theorem}{Theorem}

\newtheorem{definition}[theorem]{Definition}

\newtheorem{lemma}[theorem]{Lemma}

\newtheorem{rmk}[theorem]{Remark}

\newenvironment{pf}[1][Proof]{\noindent\textbf{#1.} }{\ \rule{0.5em}{0.5em}}
\begin{document}

\title{Robustness of Morse decomposition for non-local perturbations of the
Chafee-Infante equation}
\author{Rub\'{e}n Caballero$^{1}$, Pedro Mar\'{\i}n-Rubio$^{2}$, Jos\'{e} Valero$^{1}$\\$^{1}${\small Centro de Investigaci\'{o}n Operativa }\\{\small Universidad Miguel Hern\'{a}ndez de Elche}\\{\small Avda. de la Universidad s/n}\\{\small 03203-Elche (Alicante), Spain}\\{\small E.mails:\ ruben.caballero@umh.es,\ jvalero@umh.es}\\$^{2}${\small Dpto. Ecuaciones Diferenciales y An\'{a}lisis Num\'{e}rico}\\{\small  Universidad de Sevilla, c/ Tarfia s/n, 41012, Sevilla,
Spain}\\{\small E.mail: pmr@us.es}}
\date{}
\maketitle

\begin{abstract}
In this paper, the robustness of the Morse decomposition for the
global attractor of the Chafee-Infante problem with respect to a particular non-local
perturbation is proved. By considering the non-local perturbation of the diffusion term, it is shown that the Morse structure of the local limit problem is preserved, provided that the non-local viscosity multiplying the Laplacian operator remains sufficiently close to a positive constant.
\end{abstract}



\bigskip

\section{Introduction}
The geometric structure of the global attractor is a key feature in order to
understand the long-term dynamics of an autonomous dynamical system, as it
helps to describe the asymptotic behaviour of the phenomena under
consideration. When we deal with an infinite-dimensional dynamical system,
this question is complicated and has been solved only for particular partial
differential equations. If a system is gradient, which means that a Lyapunov
function exists, then the global attractor is characterized by the unstable
manifold of the set of stationary points $\mathcal{E}$. If, in addition,
$\mathcal{E}$ is discrete and the phase space is connected, then the attractor
is the union of the unstable sets of the equilibria \cite[Theorem
10.13]{Robinson}. It was proved in \cite{CarvLanga09} (see \cite{CostaVal16}
for the multivalued case) that a dynamical system is gradient if and only if a
Morse decomposition exists and if and only if it is dynamically gradient.
Roughly speaking, a system is dynamically gradient if the global attractor
consists of a finite disjoint family of isolated invariant sets together with
the heteroclinic connections between them provided that no homoclinic
structures can occur. The robustness of dynamically gradient systems under
perturbations was proved in \cite{ACCL2011} (see \cite{CCMV19} for the
generalization of this result to the multivalued setting).

Given $a_{0}>0$, it is well known (see for instance \cite{BabinVishik89}, \cite{KapKasVal14}) that
the local reaction-diffusion equation%
$$
u_{t}-a_{0}\Delta u=f(u)+h
$$
is gradient under general asumptions on the nonlinear function $f$. In the
particular case of the Chafee-Infante equation \cite{Henry85} the possible
connections between the invariant sets are fully described.

We are interested in a non-local reaction-diffusion equation of the form
$$
u_{t}-a\left(  l(u)\right)  \Delta u=f(u)+h,
$$
where $a$ is a real function and $l$ is a functional of $u$. This is an extension of some analysis by Prof. Chipot and collaborators (cf. \cite{ChipotLovat99} and \cite{ChipotSiegwart03}) of a non-local viscosity parabolic equation, but now including a reaction term. The existence and properties of attractors for non-local
reaction-diffusion equations with a functional of this type have been studied
for example in \cite{CaHeMa15},
\cite{CAHeMa17},
\cite{CaHeMa18},
\cite{Ahn}, 
\cite{CaHeMa18B}, 
\cite{CarHerrMar18}, \cite{CMRV22B}. However, in this non-local context it is not
easy to obtain a Lyapunov function. This is known to be true in the particular
case where $l\left(  u\right)  =\left\Vert u\right\Vert _{H_{0}^{1}}^{2}$(cf. \cite{CMRV22}, \cite{CCMV21}).

In this paper, we will consider that $l$ is a linear functional from $L^{2}(\Omega)$ into $\mathbb{R}$, in which case it is not possible to define a Lyapunov function. We consider the
non-local Chaffee-Infante equation with the term $a_{\eta}\left(  l(u)\right)
$ depending on a parameter $\eta$ and assume that $a_{\eta}\rightarrow
a_{0}$ in $C(\mathbb{R})$ in compact intervals. After definining in a suitable way a disjoint
family of isolated invariant sets $\{M_{0,\eta},M_{1,\eta},...,M_{N,\eta}\}$ we
prove that for small $\eta$ the semigroups $T_{\eta}$ associated to the perturbed problems are dinamically gradient
with respect to this family. Hence, the Morse structure of the local limit
problem is robust with respect to perturbations of this type. This result is
established in the phase spaces $L^{2}(\Omega)$ and $H_{0}^{1}(\Omega).$

The structure of the paper is as follows. In Section \ref{Setting} we introduce the framework of the problem, including the local and non-local equations, the assumptions on the nonlinearities, and the functional setting in which the corresponding semigroups are defined. Section \ref{L^{2}} deals with the analysis in the phase space $L^{2}(\Omega)$: we establish the convergence of weak solutions, complete trajectories, and global attractors as the non-local perturbation parameter tends to zero, and we prove the existence and stability of the fixed points and Morse sets that govern the dynamics. This, in turn, allows us to verify the robustness of the Morse decomposition for the perturbed problems. In Section \ref{H^{1}_{0}} we extend the analysis to the phase space $H^{1}_{0}(\Omega)$, where strong solutions are considered and the structural properties obtained in $L^{2}(\Omega)$ are refined. Finally, we conclude that the Morse structure of the local Chafee-Infante equation persists under sufficiently small non-local perturbations of the diffusion term.

We conclude this section by introducing the notation that will be used throughout the paper.  The scalar product in the space $L^{2}(\Omega)$ is denoted by $\left( \text{\textperiodcentered,\textperiodcentered
}\right)$. The norm in any Banach space $X$ is written as $\left\Vert \text{\textperiodcentered}\right\Vert _{X}.$ Also,  $\left\langle \text{\textperiodcentered,\textperiodcentered
}\right\rangle $ denotes pairing between $H_{0}^{1}\left(  \Omega\right)  $
and $H^{-1}\left(  \Omega\right)$. By a slight abuse of notation, $\left( \text{\textperiodcentered,\textperiodcentered
}\right)$ is also employed to represent the pairing between the spaces $L^{p}\left(
\Omega\right)$ and $L^{q}\left( \Omega\right)$, where $p\geq2$ is the constant from (\ref{Growth}) and $1/q+1/p=1$. Finally, we will denote by $\rightharpoonup$ the weak convergence and by $\overset{\ast}{\rightharpoonup}$ the weak star convergence.

\section{Setting of the problem\label{Setting}}

Before analysing the nonlocal perturbation of the diffusion term, it is convenient to recall the underlying local model from which it originates. If the nonlinearity $f$ satisfies the conditions stated below, the corresponding local reaction-diffusion problem
\begin{equation}
\left\{
\begin{array}{l}
u_{t}-a_{0}\dfrac{\partial^{2}u}{\partial x^{2}}=\lambda f(u),\quad \text{in }\Omega\times(0,\infty),\\[4pt]
u=0 \quad \text{on }\partial\Omega\times(0,\infty),\\[4pt]
u(0,x)=u_{0}(x)\quad\text{in }\Omega,
\end{array}
\right.
\label{2}
\end{equation}
is precisely the Chafee-Infante equation, where $a_{0}, \lambda >0 $, $\Omega=\left(  0,1\right)$. Its dynamical structure is well known and will be revisited below.

In the present work, we consider a nonlocal perturbation of the diffusion term in one spatial dimension. More precisely, we study the family of nonlocal reaction--diffusion equations
\begin{equation}
\left\{
\begin{array}
[c]{l}%
u_{t}-a_{\eta}(l(u))\dfrac{\partial^{2}u}{\partial x^{2}}=\lambda
f(u),\ \text{in }\Omega\times(0,\infty),\\
u=0\quad\text{in }\partial\Omega\times(0,\infty),\\
u(0,x)=u_{0}(x)\quad\text{in }\Omega,
\end{array}
\right.  \label{1}%
\end{equation}
where $\eta\in(0,1]$.\\
Our goal is to investigate the behaviour of solutions, the properties of the associated global attractor, and the internal structure of the attractor, with particular attention to whether the dynamical features of the classical Chafee-Infante equation are preserved under this nonlocal perturbation.

We make the following assumptions on the functions $a_{\eta}, f$, and the functional $l$:
\begin{equation}
l\in\mathcal{L}(L^{2}(%
\Omega
),\mathbb{R}),\label{l}%
\end{equation}%
\begin{equation}
\ a_{\eta}\in C(\mathbb{R})\text{ is locally Lipschitz, for each } \eta>0\label{Lip}%
\end{equation}%
\begin{equation}
a_{\eta}\left(  s\right)  \geq m>0\text{ for any }s\in
\mathbb{R}\text{,}\label{a}%
\end{equation}%
\begin{equation}
a_{\eta}\underset{\eta\rightarrow0}{\rightarrow}a_{0} \text{ in } C(\mathbb{R}) \text{ uniformly on compact intervals},
\label{aConverg}
\end{equation}
\begin{equation}
f\in C^{2}(\mathbb{R}),\ \label{Deriv}%
\end{equation}%
\begin{equation}
f\left(  0\right)  =0,\ f^{\prime}\left(  0\right)  =1,\label{fZero}%
\end{equation}%
\begin{equation}
f^{\prime\prime}\left(  u\right)  u<0\text{ for any }u\not =0,\label{Deriv2}%
\end{equation}%
\begin{equation}
\limsup_{u\rightarrow\pm\infty}\ \frac{f\left(  u\right)  }{u}<\frac{\pi
^{2}m}{\lambda}.\label{Diss2}%
\end{equation}
\begin{equation}
\left\vert f(u)\right\vert \leq \gamma \left( 1+\left\vert u\right\vert
^{p-1}\right) ,\ \text{for all }u\in \mathbb{R}\text{.}  \label{Growth}
\end{equation}
where $m, \gamma>0$ and $p\geq 2$. \\
Also, for $p> 2$,%
\begin{equation}
f(u)u\leq -\alpha \left\vert u\right\vert ^{p}+\beta ,\text{ for all }u\in 
\mathbb{R},  \label{Diss}
\end{equation}%
where $\alpha$, $\beta >0$.

\begin{rmk}
Under the hypotheses introduced above, several relationships between the conditions can be established. 
Specifically, we have the following implications:
\begin{enumerate}[label=(\roman*)]
    \item Condition (\ref{Diss}) implies (\ref{Diss2}).
    \item Condition (\ref{aConverg}) implies that $a_{0}\geq m.$
    \item Condition (\ref{Deriv2}) implies the existence of $\rho >0$ such that 
    \begin{equation}
        f^{\prime}\left(  u\right)  \leq \rho \quad \text{ for all } u\in\mathbb{R}. \label{fderiv}
    \end{equation}
    \item Conditions  (\ref{Growth}) and  (\ref{Diss}) implies that 
    \begin{equation*}
    \label{aux11}
-\kappa -\alpha_2|u|^{p}\le f(u)u\le \kappa - \alpha_1|u|^{p} ,\text{ for all }u\in 
\mathbb{R},
\end{equation*}
where $\kappa, \alpha_{1}, \alpha_{2}>0$.
\end{enumerate}
\end{rmk}

\begin{lemma}
Denote
\begin{equation*}
\varepsilon=\frac{1}{2}\min\left\{  \frac{\pi^{2}m}{\lambda}-\limsup
_{u\rightarrow+\infty}\ \frac{f\left(  u\right)  }{u}, \ \ \frac{\pi^{2}m}{\lambda
}-\limsup_{u\rightarrow-\infty}\ \frac{f\left(  u\right)  }{u}, \ \ \dfrac{\pi^{2}m}{\lambda}\right\}  .\label{EpsDef}%
\end{equation*}
Then condition (\ref{Diss2}) implies that there is $M_{\varepsilon}>0$ such
that%
\begin{equation}
f(u)u\leq M_{\varepsilon}+\left(  \frac{\pi^{2}m}{\lambda}-\varepsilon\right)
u^{2}\ \forall u\in\mathbb{R}.\label{Diss3}%
\end{equation}

\end{lemma}

\begin{pf}
Condition (\ref{Diss2}) implies the existence of $R_{\varepsilon}>0$ such
that
$$
\frac{f\left(  u\right)  }{u}\leq\frac{\pi^{2}m}{\lambda}-\varepsilon\text{ if
}\left\vert u\right\vert \geq R_{\varepsilon}.
$$
By the continuity of $f$ there is $M_{\varepsilon}>0$ such that $\left\vert
f\left(  u\right)  u\right\vert \leq M_{\varepsilon}$ if $\left\vert
u\right\vert \leq R_{\varepsilon}.$ Thus, (\ref{Diss3}) follows.
\end{pf}

\bigskip

Now, let us recall first some results concerning the fixed points of (\ref{2}),
given in \cite{ChaffeeInfante}, which are the solutions of the stationary problem
\begin{equation}
\left\{
\begin{array}
[c]{l}%
-\dfrac{\partial^{2}u}{\partial x^{2}}=\lambda
_{0}f(u),\\
u(0)=u(1)=0,
\end{array}
\right. \label{FixedChaffee}%
\end{equation}
where $\lambda_{0}=\lambda/a_{0}.$\\
The solutions to problem (\ref{FixedChaffee}) satisfy the relation%
\begin{equation}
\frac{(u^{\prime}\left(  x\right)  )^{2}}{2}+\lambda_{0}F(u(x))=\lambda
_{0}E\text{, }0\leq x\leq1,\label{EqualFixed}%
\end{equation}
for some $E\geq0$, where $F(u)=\int_{0}^{u}f(s)ds$. If $a_{0}N^{2}\pi
^{2}<\lambda\leq a_{0}(N+1)^{2}\pi^{2}$, there are exactly $2N+1$ solutions to
problem (\ref{FixedChaffee}), denoted by $v_{0}=0,\ v_{1}^{\pm},...,v_{N}%
^{\pm}.$ Each $v_{k}^{\pm}$ is associated to a unique value $E=E_{k}^{\pm}$,
which has to satisfy one of the following equalities%
\begin{align}
m\tau_{+}^{\lambda_{0}}(E)+(m-1)\tau_{-}^{\lambda_{0}}(E)  & =\frac{1}%
{\sqrt{2}},\label{TaoEqualities}\\
m\tau_{-}^{\lambda_{0}}(E)+(m-1)\tau_{+}^{\lambda_{0}}(E)  & =\frac{1}%
{\sqrt{2}},\text{ if }k=2m-1,\nonumber\\
m\tau_{+}^{\lambda_{0}}(E)+m\tau_{-}^{\lambda_{0}}(E)  & =\frac{1}{\sqrt{2}%
},\text{ if }k=2m,\nonumber
\end{align}
where
\begin{align}
\tau_{+}^{\lambda_{0}}(E)  & =\lambda_{0}^{-\frac{1}{2}}\int_{0}^{U_{+}%
(E)}(E-F(u))^{-\frac{1}{2}}du,\label{Tao+}\\
\tau_{-}^{\lambda_{0}}(E)  & =\lambda_{0}^{-\frac{1}{2}}\int_{U_{-}(E)}%
^{0}(E-F(u))^{-\frac{1}{2}}du,\label{Tao-}%
\end{align}
and $U_{+}(E)$ (resp. $U_{-}(E)$) denotes the positive (resp. negative)
inverse of the function $F$ at $E.$ We observe also that after the change of
variable $Ey^{2}=F(u)$, $0\leq y\leq1,$ $0\leq u\leq U_{+}(E)$, the function
$\tau_{+}^{\lambda_{0}}(E)$ turns into%
\begin{equation}
\tau_{+}^{\lambda_{0}}(E)=2\lambda_{0}^{-\frac{1}{2}}E^{\frac{1}{2}}\int%
_{0}^{1}\frac{y(1-y^{2})^{-\frac{1}{2}}}{f(u)}dy.\label{Tao+y}%
\end{equation}
Similarly,
\begin{equation*}
\tau_{-}^{\lambda_{0}}(E)=2\lambda_{0}^{-\frac{1}{2}}E^{\frac{1}{2}}\int%
_{-1}^{0}\frac{y(1-y^{2})^{-\frac{1}{2}}}{f(u)}dy,\label{Tao-y}%
\end{equation*}
if $Ey^{2}=F(u)$, $-1\leq y\leq 0,$ $U_{-}(E)\leq u\leq0.$

Let us recall the concept of dynamically gradient semigroup (also called
gradient-like semigroup). Let $X$ be a complete metric space with metric
$d_{X}$ and $T:\mathbb{R}^{+}\times X\rightarrow X$ be a continuous semigroup,
which means that:

\begin{enumerate}
\item $T(0,x)=x$ for all $x\in X;$

\item $T(t+s,x)=T(t,T(s,x))$ for all $x\in X$, $0\leq s\leq t;$

\item $\left(  t,x\right)  \mapsto T(t,x)$ is a continuous map.
\end{enumerate}

For $B\subset X$ and $\varepsilon>0$ we denote by $O_{\varepsilon}(B)=\{y\in
X: dist_{X}\left(  y,B\right)  <\varepsilon\}$ an $\varepsilon$-neighborhood of
$B,$ where $dist_{X}$ is the Hausdorff semidistance from $B$ to $A$ defined by
$$dist_{X}\left(  B,A\right)  =\sup_{b\in B}\inf_{a\in A}d_{X}\left(  b,a\right)  .$$

A set $K$ is invariant if $T(t,K)=K$ for all $t\geq0$. An invariant compact
set $\mathcal{A}$ is a global attractor if for any bounded set $B$ we have%
$$
dist_{X}\left(  T(t,B\right)  ,\mathcal{A})\rightarrow0\text{ as }t\rightarrow
+\infty.
$$
It is well known that if a global attractor exists then it is unique. 

A complete trajectory of $T$ is a function $\varphi:\mathbb{R}\rightarrow X$
such that $\varphi\left(  t\right)  =T(t-s,\varphi(s))$ for all $t\geq s$. A complete trajectory $\varphi$ is bounded if $\cup_{t\in\mathbb{R}%
}\varphi\left(  t\right)  $ is a bounded set. The global attractor is
characterized by the union of all bounded complete trajectories \cite[p.10]%
{LadBook}, that is,%
\begin{equation*}
\mathcal{A}=\{\varphi\left(  0\right)  :\varphi\text{ is a bounded complete
trajectory}\}.\label{CharacAttr}%
\end{equation*}

\begin{definition}
For the analysis of the dynamics generated by $T$, the following definitions are required.

\begin{enumerate}
    \item An invariant set $M$ is an \emph{isolated invariant set} for $T$ if
    there exists $\varepsilon>0$ such that  $M$ is the maximal invariant set in $O_{\varepsilon}(M)$.

    \item A family of isolated invariant sets $M=\{M_{1},...,M_{n}\}$ is said to be
disjoint if for some $\varepsilon>0$ it holds that $O_{\varepsilon}(M_{i})\cap
O_{\varepsilon}(M_{j})=\emptyset$ for all $1\leq i<j\leq n.$

    \item An homoclinic structure associated with the disjoint
family of isolated invariant sets $M$ is a subset $\{M_{k_{1}},...,M_{k_{p}%
}\}$, $p\leq n$, together with a set of bounded complete trajectories
$\{\xi_{1},...,\xi_{p}\}$ satisfying%
\begin{align*}
& dist_{X}(\xi_{j}(t),M_{k_{j}})\overset{t\rightarrow-\infty}{\longrightarrow}0,\\
& dist_{X}(\xi_{j}(t),M_{k_{j+1}})\overset{t\rightarrow+\infty}{\longrightarrow}0,
\end{align*}
for $1\leq j\leq p$, where $M_{k_{p+1}}=M_{k_{1}}$, and for any $j$ there is
$t_{j}$ such that $\xi_{j}(t_{j})\not \in M_{k_{j}}\cup M_{k_{j+1}}.$
\end{enumerate}
\end{definition}

\begin{definition}
\label{DG}Consider that the semigroup $T$ has the global attractor $\mathcal{A}$ and
let $M=\{M_{1},...,M_{N}\}$, $M_{j}\subset\mathcal{A}$, be a disjoint family of
isolated invariant sets. It is said that $T$ is dynamically gradient with respect
to $M$ if:

\begin{enumerate}
\item For any bounded complete trajectory $\xi$ there are $i,j$ such that%
\begin{align}
& dist_{X}(\xi(t),M_{j})\overset{t\rightarrow-\infty}{\rightarrow}%
0,\label{Connections}\\
& dist_{X}(\xi(t),M_{i})\overset{t\rightarrow+\infty}{\rightarrow}0.\nonumber
\end{align}

\item There is no homoclinic structure associated with $M.$
\end{enumerate}
\end{definition}

It is shown in \cite[p.2106]{ACCL2011} that if $T$ is dynamically gradient,
then the family $M$ can be reordered in such a way that if the bounded
complete trajectory $\xi$ satisfies (\ref{Connections}), it follows that
$j\leq i.$ In addition, condition 2 implies that if $j=i$, then $\xi\left(
\mathbb{R}\right)  \subset M_{i}$. Hence, it is easy to see that conditions
1-2 in Definition \ref{DG} are equivalent to saying that for any bounded
complete trajectory $\xi$ which is not contained in any $M_{i}$ there are
$i<j$ such that (\ref{Connections}) is satisfied. It is known \cite[Theorems
2.18 and 3.4]{ACCL2011} that the following properties are equivalent:

\begin{itemize}
\item $T$ is dynamically gradient;

\item $M$ is a Morse decomposition of $\mathcal{A}$ in terms of
attractor-repeller pairs (see \cite[Definition 2.10]{ACCL2011}).

\item There exists a Lyapunov function.
\end{itemize}

The weak solutions to problem (\ref{2}) generate a continuous semigroup
$T_{0}:\mathbb{R}^{+}\times L^{2}(\Omega)\rightarrow L^{2}(\Omega)$ having a
compact attractor $\mathcal{A}_{0}$, which follows from general results for
reaction-diffusion equations (see \cite[Chapter II, Theorem 4.1]{ChepVishikBook}). Moreover, the structure of the global attractor was fully
described in \cite{Henry85}. Namely, for any $y\in\mathcal{A}_{0}$ it holds
that either $y$ is a fixed point or there exists a bounded complete trajectory
$\xi$ and $t_{0}$ such that $y=\xi\left(  t_{0}\right)  $ and either
$$
\xi\left(  t\right)  \overset{t\rightarrow-\infty}{\rightarrow}0,\ \xi\left(
t\right)  \overset{t\rightarrow+\infty}{\rightarrow}v_{j}^{\pm},\text{ for
some }j,
$$
or
$$
\xi\left(  t\right)  \overset{t\rightarrow-\infty}{\rightarrow}v_{i}^{\pm
},\ \xi\left(  t\right)  \overset{t\rightarrow+\infty}{\rightarrow}v_{j}^{\pm
},\text{ for some }i>j.
$$
Moreover, all these connections exist.
It follows that if we define the disjoint family of isolated invariant sets
$M=\{M_{1},...,M_{N}\}$ given by%
\begin{equation}
M_{0}=\{0\},\ M_{1}=\{v_{1}^{+},v_{1}^{-}\},...,\ M_{N}=\{v_{N}^{+},v_{N}%
^{-}\},\label{FamilyInvariantT0}%
\end{equation}
then $T_{0}$ is dynamically gradient with respect to $M$. This is true for the semigroup $T_{0}:\mathbb{R}^{+}\times H^{1}_{0}(\Omega)\rightarrow H^{1}_{0}(\Omega)$ as well.

Concerning  the nonlocal problem (\ref{1}), it is well known \cite[Theorem 2.1]{CarHerrMar18} that it
possesses a unique weak solution for any initial condition $u_{0}\in
L^{2}(\Omega).$ In addition, the corresponding semigroup $T_{\eta}%
:\mathbb{R}^{+}\times L^{2}(\Omega)\rightarrow L^{2}(\Omega)$ has a global
attractor $\mathcal{A}_{\eta}$. This result was proved in \cite[Theorem
4.7]{CarHerrMar18} in the more general nonautonomous framework and the
autonomous setting is a particular case.

Our aim is to prove that for $\eta$ small enough problem (\ref{1}) inherits
the same Morse structure of problem (\ref{2}).

\section{The case of the phase space $L^{2}\left(  \Omega\right)  $}\label{L^{2}}
In this section we analyse the asymptotic behaviour, in the phase space $L^{2}(\Omega)$, of the solutions and the dynamical structures associated with problems (\ref{1}) and (\ref{2}). We establish the convergence of weak solutions, complete trajectories and global attractors as the parameter $\eta$ goes to  $0$, refining this convergence up to the topology of $C([0,T];L^{2}(\Omega))$. Furthermore, we show that the invariant sets that determine the dynamics---namely the fixed points and the Morse sets appearing in the decomposition---converge appropriately as $\eta$ goes to $0$. This allows us to verify the robustness of the Morse decomposition and the dynamically gradient nature of the semigroups associated with the perturbed problems.
\\ 
Throughout this section, we shall work under the following assumption, which determines the number of stationary points: 
\begin{equation}
N^{2}\pi^{2}a_{0}<\lambda\leq (N+1)^{2}\pi^{2}a_{0},
\label{CondLambda}
\end{equation}
for some $N\in\mathbb{N}$.

\subsection{Convergence of solutions and attractors}

We recall that a weak solution to problem (\ref{2}) is a function $u\in
L^{\infty}(0,T;L^{2}(\Omega))\cap L^{2}(0,T;H_{0}^{1}(\Omega))\cap
L^{p}(0,T;L^{p}(\Omega)),$ for all $T>0$, satisfying $u(0)=u_{0}$ and such
that for all $v\in H_{0}^{1}(\Omega)\cap L^{p}(\Omega)$ we have%
\begin{equation}\label{wlne}
\frac{d}{dt}(u(t),v) + a_{0}(\nabla u, \nabla v) = \lambda (f(u(t)),v),
\end{equation}
where the equality is undertood in the sense of distributions. We
note that the initial condition makes sense because our assumptions imply
that any weak solution satisfies
$$
\dfrac{du}{dt}\in L^{2}(0,T;H^{-1}(\Omega))+L^{q}(0,T;L^{q}(\Omega))\subset
L^{q}(0,T;H^{-1}(\Omega)).
$$
Observe that the previous regularity is also true for weak solutions to problem (\ref{1}),  since (\ref{l}) and the continuity of $a_{\eta}$ implies that $a_{\eta}(l(u))$ is bounded in compact intervals. \\
Hence, in view of \cite[Chapter II, Theorem 1.8]{ChepVishikBook}, it follows that $u\in
C([0,+\infty);L^{2}(\Omega)),$ $\left\Vert u\left(  t\right)  \right\Vert
_{L^{2}}$ is an absolutely continuous function and
\begin{equation}\label{firstenergy}
\frac{d}{dt}\left\Vert u\left(  t\right)  \right\Vert _{L^{2}}^{2}%
=2\langle \frac{du}{dt},u\rangle ,\textrm{ for } \textit{ a.a. }t>0,
\end{equation}
which is true for weak solutions to problem (\ref{2}) and (\ref{1}).

\begin{theorem}
\label{R10} Assume that (\ref{l})-(\ref{Diss}) hold. Let $u_{0}^{j}\rightharpoonup u_{0}$ in $L^{2}(\Omega)$,
$\eta_{j}\rightarrow0$ as $j\rightarrow\infty$. Then the sequence of weak
solutions $\{u_{\eta_{j}}($\textperiodcentered$)\}$ to problems (\ref{1})
converge to the solution $u($\textperiodcentered$)$ to problem (\ref{2})\ in
the following senses:%
$$
u_{\eta_{j}} \overset{\ast}{\rightharpoonup} u \text{  in }L^{\infty}(0,T;L^{2}(\Omega)),
$$%
$$
u_{\eta_{j}}\rightharpoonup u\text{ in }L^{2}(0,T;H_{0}^{1}(\Omega))\cap
L^{p}(0,T;L^{p}(\Omega)),
$$%
$$
u_{\eta_{j}}\rightarrow u\text{  in }L^{2}(0,T;L^{2}(\Omega)),
$$%
$$
u_{\eta_{j}}\rightarrow u\text{  in }C([\varepsilon,T]);L^{2}(\Omega))\text{ }\forall\varepsilon \in (0,T),
$$
where $T>0$ is arbitrary. Moreover, if $u_{0}^{j}\rightarrow u_{0}$ 
in $L^{2}(\Omega)$, then%
$$
u_{\eta_{j}}\rightarrow u\text{  in }C([0,T];L^{2}(\Omega)).
$$

\end{theorem}

\begin{pf}
Fix $T>0$. Let consider $u_{0}^{j}\rightharpoonup u_{0}$ in $L^{2}(\Omega)$,
$\eta_{j}\rightarrow0$ as $j\rightarrow\infty$. Since $u_{\eta_{j}}$ is a weak solution of (\ref{1}), we can multiply by $u_{\eta_{j}}$ to obtain 
$$
\dfrac{1}{2}\dfrac{d}{dt}\Vert u_{\eta_{j}}(t)\Vert_{L^{2}}^{2}+a_{\eta_{j}%
}(l(u_{\eta_{j}}))\Vert u(t)\Vert_{H_{0}^{1}}^{2}=\lambda(f(u_{\eta_{j}%
}),u_{\eta_{j}}), \quad \text{a .e. } t>0.
$$
First, let $p>2$. Using (\ref{a}) and (\ref{Diss}), we have 
\begin{equation}
\dfrac{1}{2}\dfrac{d}{dt}\Vert u_{\eta_{j}}(t)\Vert_{L^{2}}^{2}+m\Vert
u_{\eta_{j}}(t)\Vert_{H_{0}^{1}}^{2}+\alpha \lambda
\Vert u_{\eta_{j}}%
(t)\Vert_{L^{p}}^{2}\leq\lambda \beta, \quad \text{ a.e. } t>0. \label{R1}%
\end{equation}
Integrating the previous expression between $0$ and $t\in(0,T)$, it yields
\begin{equation}
\Vert u_{\eta_{j}}(t)\Vert_{L^{2}}^{2}+2m\int_{0}^{t}\Vert u_{\eta_{j}%
}(s)\Vert_{H_{0}^{1}}^{2}ds+2\alpha \lambda\int_{0}^{t}\Vert u_{\eta_{j}}%
(s)\Vert_{L^{p}}^{p}ds\leq2\lambda \beta T+\Vert u_{\eta_{j}}(0)\Vert_{L^{2}}%
^{2}.\label{R5}%
\end{equation}
Therefore, $\{u_{\eta_{j}}\}$ is bounded in
$$
L^{2}(0,T;H_{0}^{1}(\Omega))\cap
L^{p}(0,T;L^{p}(\Omega))\cap C([0,T];L^{2}(\Omega)).
$$
Also, using the Poincar\'{e} inequality, from (\ref{R1}) it follows that
\begin{equation*}
\dfrac{d}{dt}\Vert u_{\eta_{j}}(t)\Vert_{L^{2}}^{2}\leq2\lambda \beta-2m\Vert
u_{\eta_{j}}(t)\Vert_{H_{0}^{1}}^{2}\leq2\lambda \beta-2m\lambda_{1}\Vert
u_{\eta_{j}}(t)\Vert_{L^{2}}^{2}, \textrm{ a.e. $t> 0$.}
\end{equation*}
Applying the Gronwall Lemma, we get
\begin{equation}\label{valero}
\Vert u_{\eta_{j}}(t)\Vert_{L^{2}}^{2}\leq e^{-2m\lambda_{1}t}\Vert
u_{\eta_{j}}(0)\Vert_{L^{2}}^{2}+\dfrac{\lambda \beta}{m\lambda_{1}},\quad\textrm{ for $t\geq 0$.}
\end{equation}
Thus, there exists a positive constant $c_{0}$ such that
\begin{equation}\label{aux10}
\Vert u_{\eta_{j}}(t)\Vert_{L^{2}}^{2}\leq c_{0},\quad\textrm{ for all $t\geq 0$ and for all $j\geq1.$}
\end{equation}
Using (\ref{l}), (\ref{aConverg}) and the boundedness of $\{ u_{\eta_{j}}\}$ in $C([0,T];L^{2}(\Omega))$ we derive 
$$
a_{\eta_{j}}(l(u_{\eta_{j}}(t)))\rightarrow a_{0}\quad \textrm{ uniformly in $[0,T]$ }
$$
By (\ref{l}), (\ref{aConverg}) and (\ref{aux10})  there exists a positive constant $M_{c_{0}}$ such that
\begin{equation*}\label{aux20}
a_{\eta_{j}}(l(u_{\eta_{j}}(t)))\leq M_{c_{0}}\quad\textrm{ for all $t\geq 0$ and for all $j\geq1.$}
\end{equation*}
Also, since $\{u_{\eta_{j}}\}$ is bounded in $L^{2}(0,T;H_{0}^{1}(\Omega))$, it
follows that
$$
\{\Delta u_{\eta_{j}} \} \text{ is bounded in }L^{2}(0,T;H^{-1}(\Omega)),
$$
and, then,
$$
\{-a_{\eta_{j}}l(u_{\eta_{j}}))\Delta u_{\eta_{j}}\} \text{ is bounded in
}L^{2}(0,T;H^{-1}(\Omega)).
$$
In view of (\ref{Growth}), we have 
$$
\int_{0}^{T}\int_{\Omega}|f(u_{\eta_{j}}(x,t)|^{q}dxdt\leq2^{q-1}\left(
C_{1}^{q}T+C_{2}^{q}\int_{0}^{T}\Vert u_{\eta_{j}}(t)\Vert_{L^{p}}%
^{p}dt\right)  .
$$
Since $\{u_{\eta_{j}}\}$ is bounded in $L^{p}(0,T;L^{p}(\Omega)$, we have that
$$
\{f(u_{\eta_{j}})\}\text{ is bounded in }L^{q}(0,T;L^{q}(\Omega)),
$$
with $\frac{1}{q}+\frac{1}{p}=1$, and
$$
\{u_{\eta_{j}}^{\prime}\}\text{ is bounded in }L^{2}(0,T;H^{-1}(\Omega
))+L^{q}(0,T;L^{q}(\Omega)).
$$
Therefore, the Aubin-Lions Lemma implies the existence of a subsequence
$\{u_{\eta_{j}}\}$ (relabeled the same) and a function $u$ satisfying
$$
u\in L^{\infty}(0,T;L^{2}(\Omega))\cap L^{2}(0,T;H_{0}^{1}(\Omega))\cap
L^{p}(0,T;L^{p}(\Omega)),
$$%
$$
u^{\prime}\in L^{2}(0,T;H^{-1}(\Omega))+L^{q}(0,T;L^{q}(\Omega)),
$$
and such that
\begin{align}
u_{\eta_{j}} &  \overset{\ast}{\rightharpoonup}u\text{ in }L^{\infty
}(0,T;L^{2}(\Omega))\label{R12}\\
u_{\eta_{j}} &  \rightharpoonup u\text{ in }L^{2}(0,T;H_{0}^{1}(\Omega
)),\nonumber\\
u_{\eta_{j}} &  \rightharpoonup u\text{ in }L^{p}(0,T;L^{p}(\Omega
)),\nonumber\\
u_{\eta_{j}} &  \rightarrow u\text{ in }L^{2}(0,T;L^{2}(\Omega)),\nonumber\\
u_{\eta_{j}}^{\prime} &  \rightharpoonup u^{\prime}\text{ in }L^{2}%
(0,T;H^{-1}(\Omega))+L^{q}(0,T;L^{q}(\Omega)),\nonumber\\
f(u_{\eta_{j}}) &  \rightharpoonup f(u)\text{ in }L^{q}(0,T;L^{q}%
(\Omega)),\nonumber\\
-a_{\eta_{j}}(l(u_{\eta_{j}}))\Delta u_{\eta_{j}} &  \rightharpoonup
-a_{0}\Delta u\text{ in }L^{2}(0,T;H^{-1}(\Omega)),\nonumber
\end{align}
where the last convergence is obtained following the same procedure as in \cite{CMRV22B}, and the limit of the sequence $\{f(u_{\eta_{j}})\}$ has been obtained as follows.
Since $\{u_{\eta_{j}}\}$ converges to $u$ strongly in $L^{2}(0,T;L^{2}(\Omega))$, we have
\begin{equation}
\begin{aligned} u_{\eta, j}(x,t) &\rightarrow u(x,t) \quad \textit{ a.e.} \text{ in } \Omega \times (0,T), \\ u_{\eta, j}(t) &\rightarrow u(t) \quad \text{ in } L^{2}(\Omega), \textit{ a.e. } t \in (0,T). \end{aligned}\label{R11}%
\end{equation}
Since $\{f(u_{\eta_{j}})\}$ is bounded in $L^{q}(0,T;L^{q}(\Omega))$ and, by
(\ref{R11}), converges  to $f(u)$ \textit{a.e}. in $\Omega\times(0,T)$, it
follows from \cite[Lemma 1.3]{Lions} that $\{f(u_{\eta_{j}})\}$ converges weakly
to $f(u)$ in $L^{q}(0,T;L^{q}(\Omega))$. Therefore, we can pass to the limit
to conclude that $u$ is a weak solution to problem (\ref{2}).

It remains to check that $u(0)=u_{0}$. We have seen that $u\in C([0,T];L^{2}%
(\Omega))$. Consider a fixed $v\in H_{0}^{1} $ and
$\varphi\in H^{1}(0,T)$ with $\varphi(T)=0$ and $\varphi(0)\neq0.$ Since
$u_{\eta_{j}}$ is a weak solution to problem (\ref{1}), it holds that
$$
\dfrac{d}{dt}(u_{\eta_{j}}(t),v)+a_{\eta_{j}}(l(u_{\eta_{j}}(t)))(\nabla
u_{\eta_{j}}(t),\nabla v)=\lambda(f(u_{\eta_{j}}(t)),v),\quad\textit{ a.e. }%
t\in(0,T).
$$
Now, multiplying by $\varphi$ in the previous expression and integrating by parts between $0$ and $T$, we have
$$
-(u_{\eta_{j}}(0),v)\varphi(0)-\int_{0}^{T}(u_{\eta_{j}}(t),v)\varphi^{\prime
}(t)dt+\int_{0}^{T}a_{\eta_{j}}(l(u_{\eta_{j}}(t)))(\nabla u_{\eta_{j}%
}(t),\nabla v)\varphi(t)dt
$$%
$$
=\lambda\int_{0}^{T}(f(u_{\eta_{j}}(t)),v)\varphi(t)dt
$$
Taking limits in $\eta_{j}$, considering (\ref{R12}) and bearing in mind that
$u_{0}^{{j}}\rightharpoonup u_{0}$, we have
$$
-(u_{0},v)\varphi(0)+\int_{0}^{T}a_{0}(\nabla u(t),\nabla v)dt-\int_{0}%
^{T}\varphi^{\prime}(t)(u(t),v)dt
$$%
$$
=\int_{0}^{T}\lambda(f(u(t),v))\varphi(t)dt.
$$
On the other hand, we deduce from (\ref{wlne}) that
$$
-(u(0),v)\varphi(0)+\int_{0}^{T}a_{0}(\nabla u(t),\nabla v)\varphi
(t)dt-\int_{0}^{T}\varphi^{\prime}(t)(u(t),v)dt
$$%
$$
=\int_{0}^{T}\lambda(f(u(t),v))\varphi(t)dt.
$$
Comparing the expressions, we deduce that
$$
(u(0),v)\varphi(0)=(u_{0},v)\varphi(0).
$$
Since $\varphi(0)\neq0$ and $H_{0}^{1}(\Omega)$ is dense in $L^{2}(\Omega)$,
we have that $u(0)=u_{0}$.

\textbf{Convergence in $C([\varepsilon,T];L^{2}(\Omega))$.}\\
From (\ref{R1}), we have
$$
\dfrac{d}{dt}\Vert u_{\eta_{j}}(t)\Vert_{L^{2}}^{2}+2m\Vert u_{\eta_{j}}(t)\Vert_{H_{0}^{1}}^{2}%
\leq2\lambda\beta, \quad \text{ a. e. } t>0.
$$
Integrating the previous expression between $0$ and $T$, we obtain
\begin{equation}\label{valero2}
\int_{0}^{T}\Vert u_{\eta_{j}}(s)\Vert_{H_{0}^{1}}^{2}ds\leq\dfrac{\lambda\beta}
{m}+\dfrac{1}{2m}\Vert u_{\eta_{j}}(0)\Vert_{L^{2}}^{2}
\end{equation}
Multiplying  equation (\ref{1}) by $-\Delta u_{\eta_{j}}$, using (\ref{fderiv}) and (\ref{a})
we have
$$
\dfrac{d}{dt}\Vert u_{\eta_{j}}(t)\Vert_{H_{0}^{1}}^{2}+2m\Vert-\Delta u_{\eta_{j}}\Vert_{L^{2}}%
^{2}\leq2\rho \lambda\Vert u_{\eta_{j}}(t)\Vert_{H_{0}^{1}}^{2} , \quad \text{ a.e. } t>0.
$$
Integrating the previous expression between $s$ and $t$, with $0<s\leq t\leq
T$, it holds
\begin{equation}
\Vert u_{\eta_{j}}(t)\Vert_{H_{0}^{1}}^{2}+2m\int_{s}^{t}\Vert\Delta u_{\eta_{j}}(r)\Vert_{L^{2}}^{2}dr\leq\Vert u_{\eta_{j}}(s)\Vert_{H_{0}^{1}}^{2}+2\rho \lambda \int_{0}^{T}\Vert
u_{\eta_{j}}(r)\Vert_{H_{0}^{1}}^{2}dr. \label{aux0} 
\end{equation}
Again, integrating in $s$ between $0$ and $t$, we obtain
\begin{equation}\label{valero3}
t\Vert u_{\eta_{j}}(t)\Vert_{H_{0}^{1}}^{2}\leq(2\lambda \rho T+1)\int_{0}^{T}\Vert u_{\eta_{j}}(r)\Vert
_{H_{0}^{1}}^{2}dr.
\end{equation}
These formal calculations, which can be justified via Galerkin approximations,  allow us to deduce, in view of (\ref{valero2}), that the
sequence $\{u_{\eta_{j}}\}$ is bounded in $L^{\infty}(\varepsilon,T;H_{0}%
^{1}(\Omega))$. Therefore, by the uniqueness of weak solution, we have
\begin{equation}
u_{\eta_{j}}\overset{\ast}{\rightharpoonup} u\text{  in }L^{\infty}(\varepsilon
,T;H_{0}^{1}(\Omega)).\label{R6}%
\end{equation}
Since $dim (\Omega)=1$, $H^{1}_{0}(\Omega)\subset L^{\infty}(\Omega)$, and $\{f(u_{\eta_{j}})\}$ is bounded in $L^{\infty}(\varepsilon,T;L^{\infty}(\Omega))$. Also, in view of (\ref{aux0}), one infers that $\{-a_{\eta_{j}}l(u_{\eta_{j}}))\Delta u_{\eta_{j}}\}$ is bounded in $L^{2}(\varepsilon,T;L^{2}(\Omega))$ and then $\{ u_{\eta_{j}}^{\prime}\}$ is bounded in $L^{2}(\varepsilon,T;L^{2}(\Omega))$. This implies that $u_{\eta_{j}}:[\varepsilon,T] \rightarrow L^{2}(\Omega)$  are equicontinuous. By the compactness of the embedding \(H^1_0(\Omega) \subset L^2(\Omega)\), \(\{u_{n_j}(t)\}\) is relatively compact in \(L^2(\Omega)\) for any $t\in[\varepsilon,T].$ Then the Ascoli--Arzelà theorem yields $$u_{\eta_{j}} \rightarrow u \text{ in } C([\varepsilon,T];L^{2}(\Omega)), \quad \text{ for all } \varepsilon>0.$$

\textbf{Convergence in $C([0,T];L^2(\Omega))$.}\\
Let  be $v_{\eta_{j}}(t)=u_{\eta{_j}}(t)-u(t)$. A direct computation gives
\begin{align*}
\frac{1}{2} \frac{d}{dt} \|v_{\eta_{j}}(t)\|_{L^2}^2
+\bigl( -a_{\eta{_j}}(\ell(u_{\eta_j}(t))) \Delta u_{\eta_j}(t)+a_{0}\Delta u(t),v_{\eta_j}(t)\bigr) 
\\ = \lambda \bigl( f(u_{\eta_j}(t)) - f(u(t)), v_{\eta_j}(t) \bigr) 
\leq \lambda \rho \|v_{\eta_j}(t)\|^{2}_{L^{2}}, \quad \text{a. e. } t>0.
\end{align*}
We add and subtract the term $\bigl( a_{\eta_j}(\ell(u_{\eta_j}(t))) \Delta u(t), v_{\eta_j}(t) \bigr)$ to rewrite the expression as
\begin{align*}
\dfrac{1}{2}\dfrac{d}{dt}\|v_{\eta_j}(t)\|^{2}_{L^{2}}+& m\|v_{\eta_j}(t)\|^{2}_{H^{1}_{0}} \leq \lambda \rho \|v_{\eta_j}(t)\|^{2}_{L^{2}}+\left\lvert a_{\eta_j}(l(u_{\eta_j}(t)))-a_{0} \right\lvert \|\nabla u(t)\|_{L^{2}}\|\nabla v_{\eta_j}(t)\|_{L^{2}}\\
&\leq \lambda \rho \|v_{\eta_j}(t)\|^{2}_{L^{2}}+\dfrac{m}{2}\|v_{\eta_j}(t)\|^{2}_{H^{1}_{0}}+\dfrac{1}{2m}\alpha^{2}_{j}(t)\|u(t)\|^{2}_{H^{1}_{0}}, \quad \text{ a.e. } t>0,
\end{align*}
where 
$$
\alpha_j(t) = \lvert a_{\eta_j}(\ell(u_{\eta_j}(t))) - a_0\rvert \rightarrow 0 \text{ in } C([0,T]), \text{ as } j \rightarrow \infty.
$$
Then, applying the Gronwall Lemma to 
$$
\dfrac{d}{dt}\|v_{\eta_j}(t)\|^2_{L^{2}}\leq 2 \lambda \rho \|v_{\eta_j}(t)\|^{2}_{L^{2}}+\dfrac{1}{m}\alpha^{2}_{j}(t)\|u(t)\|^{2}_{H^{1}_{0}}, \quad \text{ a.e. } t>0,
$$
we get
$$
\|v_{\eta_j}(t)\|_{L^2}^2 \le \|u_{\eta_j}(0)-u_0\|_{L^2}^2 \, e^{2 \lambda \rho t} 
+ \int_0^t \frac{1}{m} \alpha_j^2(s) \|u(s)\|_{H_0^1}^2 \, e^{2 \lambda \rho (t-s)} \, ds.
$$
Since
$$
\int_0^T \frac{1}{m} \alpha_j^2(t) \|u(t)\|_{H_0^1}^2 dt\leq \dfrac{1}{m} \max_{t\in [0,T]}\{\alpha_{j}^{2}(t)\} \int_{0}^{T}\|u(t)\|^{2}_{H^{1}_{0}}dt \rightarrow 0, \text{ as } j\rightarrow \infty
$$
and $\|u_{\eta_j}(0)-u_0\|_{L^2} \to 0$, we conclude that
$$
u_{\eta_j} \to u \quad \text{in } C([0,T]; L^2(\Omega)).
$$

Finally, observe that in the case $p=2$, in view of (\ref{Diss3}), (\ref{a}), and the Poincar\'e inequality, multiplying by $u_{\eta_{j}}$ one obtains
\begin{equation*}
\dfrac{1}{2}\dfrac{d}{dt}\|u_{\eta_{j}}(t)\|^{2}_{L^{2}}+\dfrac{\lambda \varepsilon}{\pi^{2}}\|u_{\eta_{j}}(t)\|^{2}_{H^{1}_{0}}\leq \lambda M_{\varepsilon}, \quad \text{ a.e. } t>0,
\end{equation*}
which in turn allows the derivation of expressions analogous to (\ref{R5}), (\ref{aux10}), and (\ref{valero3}), and the result is obtained in the same way. 

\end{pf}

\bigskip

\begin{theorem}
\label{BCTConverg} Assume that (\ref{l})-(\ref{Diss}) hold. Let $\eta_{j}\rightarrow0$, as $j\rightarrow\infty$, and let
$\{\phi_{\eta_{j}}\left(  \text{\textperiodcentered}\right)  \}$ be a sequence
of bounded complete trajectories to problem (\ref{1}). Then there is a bounded
complete trajectory $\phi($\textperiodcentered$)$ to problem (\ref{2}) and a
subsequence $\{\phi_{\eta_{j_{m}}}\left(  \text{\textperiodcentered}\right)
\}$ such that%
$$
\phi_{\eta_{j_{m}}}\rightarrow\phi\text{  in }C([-T,T];L^{2}%
(\Omega))\text{ for all }T>0.
$$
Moreover, $\overline{\cup_{\eta\in\lbrack0,1]}\mathcal{A}_{\eta}}$ is bounded in
$H_{0}^{1}(\Omega)$ and compact in $L^{2}(\Omega).$
\end{theorem}

\begin{pf}
\textbf{Step 1. }
Let $u$ be an arbitrary weak solution of either~(\ref{1}) or~(\ref{2}), and suppose that $p>2$.

Assuming that
$$
t\geq t_{0}=\dfrac{1}{2m\lambda_{1}}\ln\left(  \dfrac{m\lambda_{1}R^{2}%
}{\lambda\beta}\right)  ,
$$
where $\Vert u(0)\Vert_{L^{2}} \leq R$, we deduce from (\ref{valero})  that
\begin{equation}\label{pedro3}
\Vert u(t)\Vert_{L^{2}}\leq K,\quad\text{ for }K=\sqrt{\dfrac{2\lambda\beta
}{m\lambda_{1}}}.
\end{equation}
Also, integrating from $t$ to $t+1$ in (\ref{R1}), we infer
that
\begin{equation}
m\int_{t}^{t+1}\Vert u(s)\Vert_{H_{0}^{1}}^{2}ds\leq \dfrac{1}{2}\Vert u(t)\Vert_{L^{2}%
}^{2}+\lambda \beta \leq \lambda \beta +\dfrac{K}{2},\quad\text{for all }t\geq t_{0}\label{R8}%
\end{equation}

If $p=2$, from (\ref{Diss3}), it follows that
$$\dfrac{d}{dt}\|u(t)\|^{2}_{L^{2}}+2m\|u(t)\|^{2}_{H^{1}_{0}} \leq 2\lambda M_{\varepsilon}+2\lambda (\dfrac{\pi^{2}m}{\lambda}-\varepsilon)\|u\|^{2}_{L^{2}}, \quad \text{ a.e. } t>0,$$
and taking into account the Poincaré inequality and $\lambda_{1}=\pi^{2}$, we get 
$$\dfrac{d}{dt}\|u(t)\|^{2}_{L^{2}}\leq 2\lambda M_{\varepsilon}-2\lambda \varepsilon\|u\|^{2}_{L^{2}} \quad \text{ a.e. } t>0.$$
Arguing as before, one can derive inequalities analogous to (\ref{pedro3}) and (\ref{R8}), and the same conclusion follows.

\textbf{Step 2. }Applying the same procedure as in Theorem \ref{R10}, we can
obtain that
$$
\Vert u(t+1)\Vert_{H_{0}^{1}}^{2}\leq(1+2\rho\lambda)\int_{t}^{t+1}\Vert
u(t)\Vert_{H_{0}^{1}}^{2}dt.
$$
Therefore, in view of (\ref{R8}), we obtain the following bound
\begin{equation}
\Vert u(t+1)\Vert_{H_{0}^{1}}\leq K_{3}\text{ if }t\geq t_{0},\label{R9}%
\end{equation}
where the constant $K_{3}>0$ does not depend on $\eta$. These are formal
calculations which can be justified via Galerkin approximations.

\textbf{Step 3. }It follows from (\ref{R9}) that there is an absorbing ball in
$H_{0}^{1}(\Omega)$ whose radius does not depend on $\eta\in\lbrack0,1]$.
Hence, $M=\overline{\cup_{\eta\in\lbrack0,1]}\mathcal{A}_{\eta}}$ is bounded
in $H_{0}^{1}(\Omega)$ and compact in $L^{2}(\Omega).$

If $\phi_{\eta_{j}}(\cdot)$ is a sequence of bounded complete trajectories to
problem (\ref{1}), then $\{\phi_{\eta_{j}}(T)\}_{j\in\mathbb{N}}\subset M$
implies that up to a subsequence $\phi_{\eta_{j}}(-T)\rightarrow y$ in
$L^{2}(\Omega)$ , for any fixed $T>0$. Theorem \ref{R10} implies that
$\phi_{\eta_{j}}$ converges in $C([-T,T];L^{2}(\Omega))$ to some solution
$\phi$ to (\ref{2}). If we choose successive subsequences for $-2T,-3T,\ldots
,$ and apply the standard diagonal procedure, we obtain that a subsequence
$\phi_{\eta_{j_{m}}}$ converges to a complete trajectory $\phi$ to (\ref{2})
in $C([-T,T];L^{2}(\Omega))$ for any $T>0$. Since $\cup_{t\in\mathbb{R}}%
\phi\left(  t\right)  \subset M$, it follows that $\phi$ is a bounded complete
trajectory to problem (\ref{2}).
\end{pf}

\bigskip

\begin{theorem}
Under conditions (\ref{l})-(\ref{Diss}), it fulfills that
$dist_{L^{2}}(\mathcal{A}_{\eta},\mathcal{A}_{0})\rightarrow0$ as
$\eta\rightarrow0.$
\end{theorem}
\begin{pf}
By contradiction, let be $\delta >0$ and a sequence $y_{\varepsilon_{n}} \in \mathcal{A}_{\varepsilon_{n}}$ such that $$dist_{L^{2}}(y_{\varepsilon_{n}},\mathcal{A}_{0}) >\delta.$$
For each $y_{\varepsilon_{n}} \in \mathcal{A}_{\varepsilon_{n}}$, there exists a bounded complete trajectory $u_{\varepsilon_{n}}$ of problem (\ref{1}) such that $y_{\varepsilon_{n}}=u_{\varepsilon_{n}}(0)$. In view of Theorem \ref{BCTConverg}, we obtain that up to a sequence, for every $T>0$, $u_{\varepsilon_{n}}$ converges to a bounded complete trajectory $u$ of problem (\ref{2}) in the space $C([-T,T];L^{2}(\Omega))$. Thus, $u(t) \in \mathcal{A}_{0}$ for any $t\in  \mathbb{R}$. Hence, we deduce that
$$y_{\varepsilon_{n}}=u_{\varepsilon_{n}}(0)\rightarrow u(0)\in \mathcal{A}_{0},$$
which is a contradiction.
\end{pf}

\subsection{Existence and convergence of the Morse sets}
We consider the elliptic problem%
\begin{equation}
\left\{
\begin{array}
[c]{l}%
-a_{\eta}(l(v)\dfrac{\partial^{2}v}{\partial x^{2}}=\lambda f(v),\ \text{in
}\left(  0,1\right)  ,\\
v(0)=v(1)=0.
\end{array}
\right. \label{Fixed}%
\end{equation}

In order to study this problem we will use the known results about fixed
points for the Chafee-Infante equation. For any $d\in\mathbb{R}$ we consider
the problem%
\begin{equation}
\left\{
\begin{array}
[c]{l}%
-a_{\eta}(d)\dfrac{\partial^{2}v}{\partial x^{2}}=\lambda f(v),\ \text{in
}\left(  0,1\right)  ,\\
v(0)=v(1)=0,
\end{array}
\right. \label{Fixed2}%
\end{equation}
and it is clear that $v$ is a solution to problem (\ref{Fixed}) if and only if
it is a solution to problem (\ref{Fixed2}) with $d=l(v).$ If we denote
$\widetilde{\lambda}=\widetilde{\lambda}(\eta,d)=\lambda/a_{\eta}(d)$, then
problem (\ref{Fixed2}) turns into%
\begin{equation}
\left\{
\begin{array}
[c]{l}%
-\dfrac{\partial^{2}v}{\partial x^{2}}=\widetilde{\lambda}f(v),\ \text{in
}\left(  0,1\right)  ,\\
v(0)=v(1)=0.
\end{array}
\right. \label{Fixed3}%
\end{equation}
As said before, if $\pi^{2}N^{2}<\widetilde{\lambda}\leq\pi^{2}\left(
N+1\right)  ^{2}$, then problem (\ref{Fixed3}) possesses exactly $2N+1$ fixed
points, denoted by $v_{0}=0,\ v_{\eta,1}^{\pm},...,v_{\eta,N}^{\pm}$.

Let%
\begin{align*}
d_{\eta,k}^{+}  & =\sup\{d:\lambda>a_{\eta}(\overline{d})\pi^{2}%
k^{2},\ \forall \overline{d}\in [0,d]\},\\
d_{\eta,k}^{-}  & =\inf\{d:\lambda>a_{\eta}(\overline{d})\pi^{2}%
k^{2},\ \forall \overline{d}\in [d,0]\}.
\end{align*}
From condition (\ref{CondLambda}) we deduce that $d_{\eta,k}^{+}\in
(0,+\infty]$, $d_{\eta,k}^{-}\in\lbrack-\infty,0)$, for $\eta$ small enough. For any $d_{\eta,k}%
^{-}<d<d_{\eta,k}^{+}$ and $1\leq k\leq N$ there exists the fixed point
$v_{\eta,k}^{d}$ of (\ref{Fixed2}), where either $v_{\eta,k}^{d}=v_{\eta
,k}^{+}$ or $v_{\eta,k}^{d}=v_{\eta,k}^{-}.$

\begin{theorem}\label{numsol}
Under hypotheses (\ref{l})--(\ref{Diss2}) and (\ref{CondLambda}), 
there exists $\eta_{0}>0$ such that, for all $\eta\leq\eta_{0}$ 
and each $1\leq k\leq N$, problem \textnormal{(\ref{Fixed})} 
admits at least two solutions $v_{k,\eta}^{+}, v_{k,\eta}^{-}$ 
with exactly $k-1$ zeros in $(0,1)$.
\end{theorem}

\begin{pf}
By $a_{\eta}(0)\rightarrow a_{0}$ and condition (\ref{CondLambda}), there is
$\eta_{0}>0$ such that
$$
\lambda>a_{\eta}\left(  0\right)  \pi^{2}N^{2}\text{ if }\eta\leq\eta_{0}.
$$

If $l(v_{\eta,k}^{0})=0$, then $v_{\eta,k}^{0}$ is a solution to (\ref{Fixed})
and the proof is finished. Hence, we consider the case where $l(v_{\eta,k}%
^{0})>0$, while the case $l(v_{\eta,k}^{0})<0$ is analyzed similarly.

First, let $d_{\eta,k}^{+}<+\infty$. We need to prove the existence of
$0<d_{\eta,k}^{\ast}<d_{\eta,k}^{+}$ satisfying $l\left(  v_{\eta,k}%
^{d_{\eta,k}^{\ast}}\right)  =d_{\eta,k}^{\ast}$. We know from \cite[Theorem 5.5]{ChaffeeInfante} that $v_{\eta,k}^{d_{\eta,k}^{+}}=0$ and then $l\left(
v_{\eta,k}^{d_{\eta,k}^{+}}\right)  =0$. Multiplying (\ref{Fixed2}) by
$v_{\eta,k}^{d}$ we obtain by (\ref{a}), (\ref{Diss3}) and the Poincar\'{e}
inequality that%
\begin{align*}
\left\Vert v_{\eta,k}^{d}\right\Vert _{H_{0}^{1}}^{2}  & \leq\frac{\lambda
}{a_{\eta}\left(  d\right)  }\left(  f\left(  v_{\eta,k}^{d}\right)  ,v_{\eta,k}%
^{d}\right)  \leq\frac{\lambda}{m}\left(  M_{\varepsilon}+\left(  \frac
{\pi^{2}m}{\lambda}-\varepsilon\right)  \left\Vert v\right\Vert _{L^{2}}%
^{2}\right) \\
& \leq\frac{\lambda M_{\varepsilon}}{m}+\left(  \pi^{2}-\frac{\lambda
\varepsilon}{m}\right)  \frac{1}{\pi^{2}}\left\Vert v_{\eta,k}^{d}\right\Vert
_{H_{0}^{1}}^{2},
\end{align*}
and then%
$$
\left\Vert v_{\eta,k}^{d}\right\Vert _{H_{0}^{1}}^{2}\leq \dfrac{M_{\varepsilon} \pi^{2} }{\varepsilon}
\text{ for all }d\in\lbrack0,d_{\eta,k}^{+}].
$$
Hence, for any sequence $d_{j}\rightarrow d_{\eta,k}^{+}$, $0<d_{j}<d_{\eta
,k}^{+},$ we obtain, passing to a subsequence, that $v_{\eta,k}^{d_{j}%
}\rightarrow v$ in $L^{2}(\Omega)$ for some element $v$. Since $f$ is a
continuous function, the embedding $H_{0}^{1}(\Omega)\subset C([0,1])$ implies
the boundedness of $\{f(v_{\eta,k}^{d_{j}})\}$ in $C([0,1])$ and,
consequently, we have%
$$
\left\Vert \left(  v_{\eta,k}^{d_{j}}\right)  _{xx}\right\Vert _{L^{2}}%
\leq\frac{\lambda}{a\left(  d_{j}\right)  }\left\Vert f(v_{\eta,k}^{d_{j}%
})\right\Vert _{L^{2}}\leq C.
$$
Hence, $v_{\eta,k}^{d_{j}}$ is bounded in $H^{2}(\Omega)$ and we derive that
$v_{\eta,k}^{d_{j}}\rightarrow v$ in $H_{0}^{1}(\Omega)$ and $C^{1}([0,1])$ as
well. In addition, $f(v_{\eta,k}^{d_{j}})\rightarrow f\left(  v\right)  $ in
$C([0,1])$. Then for any $\xi\in H_{0}^{1}(\Omega)$ we pass to the limit in
the equality%
$$
\left(  \left(  v_{\eta,k}^{d_{j}}\right)  _{x},\xi_{x}\right)  =\frac
{\lambda}{a(d_{j})}\left(  f\left(  v_{\eta,k}^{d_{j}}\right)  ,\xi\right)
$$
to obtain that%
$$
\left(  v_{x},\xi_{x}\right)  =\frac{\lambda}{a(d_{\eta,k}^{+})}\left(
f\left(  v\right)  ,\xi\right)  .
$$
Thus, $v$ is a solution to (\ref{Fixed2}) with $d=d_{\eta,k}^{+}$. The convergence
$v_{\eta,k}^{d_{j}}\rightarrow v$ in $C^{1}([0,1])$ implies that $v$ cannot be
one of the fixed points with less than $k+1$ zeros in $[0,1]$. Hence, the
equality $\lambda=a(d_{\eta,k}^{+})\pi^{2}k^{2}$ implies that $v=0$. As the
limit is the same for every sequence we find that $v_{\eta,k}^{d_{j}}\rightarrow0$
as $d_{j}\rightarrow d_{\eta,k}^{+}$ from the left. Combining this with the
continuity of the map $[0,d_{\eta,k}^{+})\ni d\mapsto v_{\eta,k}^{d}\in
L^{2}(\Omega)$ \cite[Theorem 5.5]{ChaffeeInfante}, we obtain that the function
$g:[0,d_{\eta,k}^{+}]\rightarrow\mathbb{R}$ given by $g\left(  d\right)
=l(v_{\eta,k}^{d})$ is continuous. Also, $g\left(  0\right)  >0,\ g\left(
d_{\eta,k}^{+}\right)  =0$. Therefore, the Bolzano theorem gives the existence of $d_{\eta,k}^{\ast}\in(0,d_{\eta,k}^{+}) $
satisfying $g(d_{\eta,k}^{\ast})=l\left(  v_{\eta,k}^{d_{\eta,k}^{\ast}%
}\right)  =d_{\eta,k}^{\ast}$, as required.

When $d_{\eta,k}^{+}=+\infty$, the results follows directly from the
continuity and boundednes for $d\in\lbrack0,+\infty)$ of the function
$g\left(  d\right)  .$
\end{pf}

\bigskip

\begin{lemma}
\label{TaoConverg} Assume conditions (\ref{aConverg})-(\ref{Deriv2}). Let $d_{j},E_{j},\eta_{j}\rightarrow0$ and let $\tau_{\pm
}^{d_{j},\eta_{j}}(E_{j})=\tau_{\pm}^{\tfrac{\lambda}{a_{\eta_j}(d_j)}}(E_j)$ be the functions (\ref{Tao+})-(\ref{Tao-}) for
problem (\ref{Fixed3}). Then%
$$
\lim_{j\rightarrow\infty}\ \tau_{\pm}^{d_{j},\eta_{j}}(E_{j})=\frac
{\sqrt{a_{0}}\pi}{\sqrt{2\lambda}}.
$$

\end{lemma}

\begin{pf}
We prove the result for $\tau_{+}^{d_{j},\eta_{j}}(E_{j})$.

In view of (\ref{fZero})\ and (\ref{Deriv2}) for any $\gamma>0$ there is
$\delta>0$ such that%
\begin{equation}
(1-\gamma)u\leq f(u)\leq(1+\gamma)u,\ \text{if }u\in(0,\delta).\label{Ineqf}%
\end{equation}
Thus,
\begin{equation}
\frac{1}{1+\gamma}\leq\frac{u}{f\left(  u\right)  }\leq\frac{1}{1-\gamma
}\text{, if }u\in(0,\delta).\label{Ineqf2}%
\end{equation}
Further, for any $\delta>0$ we find $0<\sigma<E_{+}$ such that if
$0<E\leq\sigma$, then $U_{+}(E)\leq\delta$. Integrating in (\ref{Ineqf}) we
obtain%
$$
\frac{1-\gamma}{2}u^{2}\leq F(u)\leq\frac{1+\gamma}{2}u^{2}\text{ if }0\leq
u\leq\delta.
$$
We make the change of variable $E_{j}y^{2}=F(u)$. Then%
$$
\left(  \frac{1-\gamma}{2E_{j}}\right)  ^{\frac{1}{2}}u\leq y\leq\left(
\frac{1+\gamma}{2E_{j}}\right)  ^{\frac{1}{2}}u\text{ if }0<E_{j}\leq
\sigma,\ 0\leq y\leq1.
$$
Dividing the previous inequality by $\left(  \frac{\lambda}{a_{\eta_{j}}%
(d_{j})}\right)  ^{\frac{1}{2}}f(u)$ and using (\ref{Ineqf2}) we get%
\begin{align*}
\left(  \frac{a_{\eta_{j}}(d_{j})(1-\gamma)}{2\lambda E_{j}(1+\gamma)^{2}%
}\right)  ^{\frac{1}{2}}  & \leq\left(  \frac{a_{\eta_{j}}(d_{j})}{\lambda
}\right)  ^{\frac{1}{2}}\frac{y}{f\left(  u\right)  }\\
& \leq\left(  \frac{a_{\eta_{j}}(d_{j})(1+\gamma)}{2\lambda E_{j}%
(1-\gamma)^{2}}\right)  ^{\frac{1}{2}}\text{ if }0<E_{j}\leq\sigma,\ 0\leq
y\leq1.
\end{align*}
Multiplying by $2\sqrt{E_{j}}(1-y^{2})^{-\frac{1}{2}}$ and integrating over
$(0,1)$ we have%
\begin{align*}
\pi\left(  \frac{a_{\eta_{j}}(d_{j})(1-\gamma)}{2\lambda(1+\gamma)^{2}%
}\right)  ^{\frac{1}{2}}  & \leq\left(  \frac{a_{\eta_{j}}(d_{j})}{\lambda
}\right)  ^{\frac{1}{2}}\int_{0}^{1}\frac{2E_{j}^{\frac{1}{2}}y(1-y^{2}%
)^{-\frac{1}{2}}}{f\left(  u\right)  }=\tau_{+}^{d_{j},\eta_{j}}(E_{j})\\
& \leq\pi\left(  \frac{a_{\eta_{j}}(d_{j})(1+\gamma)}{2\lambda(1-\gamma)^{2}%
}\right)  ^{\frac{1}{2}}\text{ if }0<E_{j}\leq\sigma,
\end{align*}
where we have used (\ref{Tao+y}). From this inequality and $a_{\eta_{j}}%
(d_{j})\rightarrow a_{0}$ the result follows.
\end{pf}

\bigskip

\begin{lemma}
\label{NotConv0} Assume the conditions of Theorem \ref{numsol}. Let $\{v_{\eta_{j}}^{k}\},$ where $\eta_{j}\rightarrow0$ as
$j\rightarrow\infty$, be a sequence of fixed points having $k-1$ zeros in
$\left(  0,1\right)  $, where $k=1,2,...,N$. Then $v_{\eta_{j}}^{k}$ cannot
converge to $0.$
\end{lemma}

\begin{pf}
By contradiction, let suppose $v_{\eta_{j}}^{k}\rightarrow0$ in $L^{2}(0,1)$. Arguing as in the proof of Theorem \ref{numsol}, we obtain that the sequence ${v_{\eta_{j}}^{k}}$ is bounded in $H^{2}(\Omega)$. The compact
embedding $H^{2}(\Omega) \subset C^{1}([0,1])$ implies that $v_{\eta_{j}}%
^{k}\rightarrow0$ in $C^{1}([0,1])$. In particular, $$\dfrac{dv_{\eta_{j}}^{k}}{dx}(0)\rightarrow 0.$$ From (\ref{EqualFixed}) the value $E_{j}$ corresponding
to $v_{\eta_{j}}^{k}$ is given by
$$
E_{j}=\dfrac{a_{\eta_{j}}(l(v_{\eta_{j}}^{k}))}{2\lambda}\left(
\dfrac{dv_{\eta_{j}}^{k}}{dx}(0)\right)  ^{2},
$$
so $E_{j}\rightarrow0.$ Then by Lemma \ref{TaoConverg} we have
$$
\lim_{j\rightarrow\infty}\ \tau_{\pm}^{d_{j},\eta_{j}}(E_{j})=\frac
{\sqrt{a_{0}}\pi}{\sqrt{2\lambda}},
$$
where $d_{j}=l(v_{\eta_{j}}^{k})\rightarrow0$. By (\ref{TaoEqualities}) one of
the following equalities must hold:%
\begin{align}
m\tau_{+}^{d_{j},\eta_{j}}(E_{j})+(m-1)\tau_{-}^{d_{j},\eta_{j}}(E_{j})  &
=\frac{1}{\sqrt{2}},\label{TaoEqualities2}\\
m\tau_{-}^{d_{j},\eta_{j}}(E_{j})+(m-1)\tau_{+}^{d_{j},\eta_{j}}(E_{j})  &
=\frac{1}{\sqrt{2}},\ ,\text{ if }k=2m-1,\nonumber\\
m\tau_{+}^{d_{j},\eta_{j}}(E_{j})+m\tau_{-}^{d_{j},\eta_{j}}(E_{j})  &
=\frac{1}{\sqrt{2}},\ \text{\ if }k=2m.\nonumber
\end{align}
However, as $E_{j}\rightarrow0$ and $\lambda>N^{2}\pi^{2}a_{0}\geq k^{2}%
\pi^{2}a_{0}$, there is $j_{0}$ such that for $j\geq j_{0}$ we get%
$$
\tau_{\pm}^{d_{j},\eta_{j}}(E_{j})<\frac{1}{\sqrt{2}k},
$$
and then (\ref{TaoEqualities2}) is impossible. Thus, $v_{\eta_{j}}^{k}$ cannot
converge to $0.$
\end{pf}

\begin{theorem}
\label{FixedConverg}Suppose (\ref{l})--(\ref{Diss2}) and (\ref{CondLambda}). Let $\{v_{\eta_{j}}^{k}\},$ where $\eta_{j}\rightarrow0$
as $j\rightarrow\infty$, be a sequence of fixed points having $k-1$ zeros in
$\left(  0,1\right)  $ and such that the sign of $\left(  v_{\eta_{j}}%
^{k}\right)  ^{\prime}\left(  0\right)  $ does not change, where
$k=1,2,...,N$. Then $v_{\eta_{j}}^{k}\underset{j\rightarrow\infty
}{\rightarrow}v$ strongly in $C^{1}([0,1])$ and weakly in $H^{2}(\Omega)$,
where either $v=v_{k}^{+}$ or $v=v_{k}^{-}.$

If\ $\{v_{\eta_{j}}\},$ where $\eta_{j}\rightarrow0$ as $j\rightarrow\infty$,
is a sequence of fixed points such that the number of zeros of $v_{\eta_{j}}$
in $\left(  0,1\right)  $ is greater than $N-1$, then $v_{\eta_{j}%
}\underset{j\rightarrow\infty}{\rightarrow}0$ strongly in $C^{1}([0,1])$ and
weakly in $H^{2}(\Omega).$
\end{theorem}

\begin{pf}
Let $\{v_{\eta_{j}}\},$ where $\eta_{j}\rightarrow0$ as $j\rightarrow\infty$,
be a sequence of fixed points. Arguing as in the proof of Lemma \ref{NotConv0}
we prove that $\{v_{\eta_{j}}\}$ is bounded in $H^{2}(\Omega)$ and relatively
compact in $C^{1}([0,1])$. Passing to a subsequence, $v_{\eta_{j}}\rightarrow
v$ weakly in $H^{2}(\Omega)$ and strongly in $C^{1}([0,1])$ for some $v\in
H^{2}(\Omega)\cap H^{1}_{0}(\Omega)$. The continuity of the function$\ f\left(
\text{\textperiodcentered}\right)  $ and (\ref{aConverg}) imply then that%
\begin{align*}
a_{\eta_{j}}\left(  l(v_{\eta_{j}})\right)   & \rightarrow a\left(  l\left(
v\right)  \right)  ,\ \\
f\left(  v_{\eta_{j}}\right)   & \rightarrow f\left(  v\right)  \text{ in
}C([0,1]).
\end{align*}
Pasing to the limit we obtain that $v$ satisfies the equality%
$$
-a\left(  l(v\right)  )\dfrac{\partial^{2}v}{\partial x^{2}}=\lambda f(v),
$$
so $v$ is a fixed point.

First, assume that the number of zeros of $v_{\eta_{j}}$ in $\left(  0,1\right)  $ is
at least $N$. We need to prove that $v=0$. By contradiction, let $v\not =0$.
In such a case, either $v=v_{k}^{+}$ or $v=v_{k}^{-}$, where $1\leq k\leq N$,
so $v$ possesses $k-1$ simple zeros in $(0,1)$. Since $v_{\eta_{j}}\rightarrow v$ in
$C^{1}([0,1])$, it follows that $v_{\eta_{j}}$ has exactly $k-1$ simple zeros
for $j\geq j_{0}$. But this contradicts our hypothesis. As the limit for any subsequence of $\{v_{\eta_{j}}\}$ is always $0$, a standard
contradiction argument shows that the whole sequence converges to $0.$

Second, assume that the sequence $\{v_{\eta_{j}}\}=\{v_{\eta_{j}}^{k}\}$ has $k-1$
zeros in $\left(  0,1\right)  $, where $k=1,2,...,N$, and  assume that the sign of
$\left(  v_{\eta_{j}}^{k}\right)  ^{\prime}\left(  0\right)  $ does not
change. We need to prove that either $v=v_{k}^{+}$ or $v=v_{k}^{-}.$ By Lemma
\ref{NotConv0} $v$ cannot be equal to $0$, so either $v=v_{p}^{+}$ or
$v=v_{p}^{-}$ with $1\leq p.$ By contradiction, let $p\not =k$. Since
$v_{\eta_{j}}\rightarrow v$ in $C^{1}([0,1])$, we know that $v_{\eta_{j}}$ has
exactly $p-1$ simple zeros for $j\geq j_{0}$, which is a contradiction. Hence,
$p=k.$ As the sign of $\left(  v_{\eta_{j}}^{k}\right)  ^{\prime}\left(
0\right)  $ does not change, the limit $v$ is unique, so the whole sequence
converges to it.
\end{pf}

\bigskip

We choose close disjoint $\delta$-neighborhoods $U_{k}=\overline{O_{\delta}(M_{k})}$ in
which the sets $M_{k}$ (see (\ref{FamilyInvariantT0})) are maximal invariant.

For any $\eta\in(0,1]$ we denote by $\Theta_{k,\eta},$\ $k=1,2,...,$ the set
of all fixed points having $k-1$ zeros in $\left(  0,1\right)  $, and by
$\mathbb{K}_{\eta}$ the set of all bounded complete trajectories of problem
(\ref{1}). We observe that $\Theta_{k, \eta}\subset\mathbb{K}_{\eta}$ for any
$k=1,2.,,,$ Also, let $\widetilde{\Theta}_{N,\eta}=\cup_{k\geq N+1}\Theta
_{k,\eta}$. We define the Morse sets $M_{k,\eta}$, $k=0,1,...,N, $ by
\begin{equation}
M_{k,\eta}=\{y:y=\phi\left(  0\right)  \text{, where }\phi\in\mathbb{K}_{\eta
}\text{ and }\phi\left(  \mathbb{R}\right)  \subset U_{k}%
\},\ k=0,1,...,N.\label{FamilyInvariant}%
\end{equation}
It follows from Theorem \ref{FixedConverg} that for $\eta$ small enough we
have $\Theta_{k,\eta}\subset M_{k,\eta}$, $1\leq k\leq N$, $0\cup
\widetilde{\Theta}_{N,\eta}\subset M_{0,\eta}.$ Moreover, from their definition
it is easy to see that the sets $M_{k,\eta}$ are invariant.

\begin{lemma}
\label{ConvergMk} The invariant sets $M_{k,\eta}$ defined above fullfil 
\begin{equation}\label{pedro4}
 \sup_{1 \le k \le N} \left (dist_{L^{2}}(M_{k,\eta}, M_{k})
+ dist_{L^{2}}(M_{k}, M_{k,\eta}) \right) 
\xrightarrow[\eta \to 0]{} 0.
\end{equation}
\end{lemma}

\begin{pf}
We prove first that $dist_{L^{2}}(M_{k,\eta},M_{k})\underset{\eta
\rightarrow0}{\rightarrow}0$. By contradiction, assume that there is
$k$,\ $\varepsilon>0$ and sequences $\eta_{j}\rightarrow0$, $y_{j}\in
M_{k,\eta_{j}}$ such that
$$
dist_{L^{2}}(y_{j},M_{k})>\varepsilon.
$$
We observe that $y_{j}=\phi_{j}\left(  0\right)  $, $\phi_{j}\in
\mathbb{K}_{\eta_{j}}$. By Theorem \ref{BCTConverg}, up to a subsequence,
$y_{j}\rightarrow y_{0}=\phi(0)$, where $\phi($\textperiodcentered$)$ is a
bounded complete trajectory of problem (\ref{2}). Since $\phi(t)\in U_{k}$,
for all $t\in\mathbb{R}$, the only possibility is that $\phi$ is identically
equal to either $v_{k}^{+}$ or $v_{k}^{-}$. Then $dist_{L^{2}}(y_{j},M_{k}%
)\rightarrow0$, which is a contradiction.

Second, Theorems \ref{numsol} and \ref{FixedConverg} imply that $dist_{L^{2}}(M_{k},M_{k,\eta
})\underset{\eta\rightarrow0}{\rightarrow}0$.

\end{pf}

\bigskip

\begin{lemma}
\label{MaximalInvMk}There is $\eta_{0}>0$ such that the sets $M_{k,\eta}$ are
maximal invariant in $U_{k}$ for any $k$ and $\eta\leq\eta_{0}.$
\end{lemma}

\begin{pf}
We have seen that there is $\eta_{0}$ such that the sets $M_{k,\eta}$ are
non-empty for $\eta\leq\eta_{0}$. Let $M_{\eta}\subset U_{k}$ be an invariant
set. For any $y\in M_{\eta}$ there is a complete trajectory $\phi\left(
\text{\textperiodcentered}\right)  \in\mathbb{K}_{\eta}$ such that
$\phi\left(  \mathbb{R}\right)  \subset M_{\eta}\subset U_{k}$, so $y\in M_{k,\eta}$.
Hence, $M_{k,\eta}$ is maximal in $U_{k}.$
\end{pf}

\subsection{Robustness of the Morse decomposition}

Let us prove the main result of this paper concerning the robustness of Morse
decompositions for problems (\ref{2})-(\ref{1}).

We recall the following abstract theorem about the robustness of Morse decompositions.

\begin{theorem}
\label{Robust}\cite{CarvLanga09} Let $X$ be a Banach space and let $T_{\eta
}:\mathbb{R}^{+}\times X\rightarrow X$, $\eta\in\lbrack0,1]$, be a family of
continuous semigroups having the global attractor $\mathcal{A}_{\eta}$. We
assume that:

\begin{enumerate}
\item $\overline{\bigcup_{\eta\in\lbrack0,1]}\mathcal{A}_{\eta}}$ is compact.

\item $T_{0}$ is dynamically gradient with respect to the disjoint family of
isolated invariant sets $M=\{M_{0},...,M_{N}\}$, $M_{j}\subset\mathcal{A}_{0}.$

\item $\mathcal{A}_{\eta}$  has a finite number of isolated invariant sets, $M_{\eta
}=\{M_{0,\eta},...,M_{N,\eta}\}$, which behave upper
and lower semi-continuously as $\eta \rightarrow 0$; i.e.,
$$
\sup_{1 \le k \le N} \left( dist_{X}(M_{k,\eta}, M_{k})
+ dist_{X}(M_{k}, M_{k,\eta}) \right)
\xrightarrow[\eta \to 0]{} 0 .
$$

\item $\left\Vert T_{\eta}(t.x)-T_{0}(t,x)\right\Vert_{X} \overset{\eta
\rightarrow 0}{\rightarrow}0$ uniformly for $t$ in compact set of
$[0,+\infty)$ and $x$ in compact sets of $X.$

\item There is $\eta_{0}>0$ and neighborhoods $U_{i}$ of $M_{i}$ such that
$M_{i,\eta}$ is the maximal invariant set for $T_{\eta}$ in $U_{i}$ for each
$i$ and every $0<\eta\leq\eta_{0}.$
\end{enumerate}

Then there is $\eta_{1}>0$ such that $T_{\eta}$ is dynamically gradient with
respect to $M_{\eta}$ for each $0<\eta\leq\eta_{1}$. Also,
$$
\mathcal{A}_{\eta}=\bigcup_{k=0}^{N}W^{u}(M_{k,\eta}),
$$
where
$$
W^{u}(M_{k,\eta})=\{y:\text{there is a bounded complete trajectory }\xi\text{
such that }\xi\left(  t\right)  \overset{t\rightarrow-\infty}{\rightarrow}y\}
$$
is the unstable set of $M_{i,\eta}$
\end{theorem}

We will apply Theorem \ref{Robust} to our problem (\ref{1}).

\begin{theorem}
\label{Robustness}
Assume that conditions (\ref{l})--(\ref{Diss}) and (\ref{CondLambda}) hold. Let us consider the disjoint family of isolated invariant sets $M_{\eta
}=\{M_{0,\eta},...,M_{N,\eta}\}$, where $M_{k,\eta}$ are defined in
(\ref{FamilyInvariant}). Then there is $\eta_{1}>0$ such that $T_{\eta}$ is
dynamically gradient with respect to $M_{\eta}$ for each $0<\eta\leq\eta_{1}$.
Also,
$$
\mathcal{A}_{\eta}=\cup_{k=0}^{N}W^{u}(M_{k,\eta}).
$$

\end{theorem}

\begin{pf}
We have seen in Section \ref{Setting} that $T_{0}$ is dynamically gradient
with respect to the disjoint family of isolated invariant sets $M$ defined in
(\ref{FamilyInvariantT0}). Properties 1 and 3-5 are proved in Theorems
\ref{R10}, \ref{BCTConverg}\ and Lemmas \ref{ConvergMk}, \ref{MaximalInvMk}.
Thus, the result follows from Theorem \ref{Robust}.
\end{pf}

\begin{rmk}
Throughout this work we have assumed that $N\in \mathbb{N}$. The case $N=0$
is trivial, as there is only one Morse set. Indeed, when $0<\lambda \leq
a_{0}\pi ^{2}$, $v_{0}=0$ is the only fixed point in the limit local problem
(\ref{2}) and $\mathcal{A}_{0}=M_{0}=\{0\}$. In this case, $M_{\eta
}=\{M_{0,\eta }\}$ and we deduce from Theorem \ref{Robustness} and Lemma \ref%
{ConvergMk} that $\mathcal{A}_{\eta }=M_{0,\eta }$ and 
\[
dist_{L^{2}}(\mathcal{A}_{\eta },0)\rightarrow 0\text{ as }\eta \rightarrow 0%
\text{.}
\]
\end{rmk}

\section{The case of the phase space $H_{0}^{1}\left(  \Omega\right)  $}\label{H^{1}_{0}}
In the previous sections we have established the convergence of weak solutions, complete trajectories and global attractors in the phase space $L^{2}(\Omega)$, together with the corresponding structural properties of the associated dynamical systems. We now show that analogous results remain valid when the evolution is considered in the more regular phase space $H^{1}_{0}(\Omega)$. In this setting, the solutions have additional regularity, allowing us to work with strong solutions and to refine the compactness and stability arguments used before. 
The next results provide the convergence of strong solutions and  bounded complete trajectories, as well as the behaviour of the invariant sets, extending to $H^{1}_{0}(\Omega)$ the framework previously developed in $L^{2}(\Omega)$.

We recall that, for $u_{0}\in H^{1}_{0}(\Omega)$, a strong solution to problem (\ref{1}) is a weak solution with the extra regularity $u\in L^{\infty}(0,T;H^{1}_{0}(\Omega))\cap  L^{2}(0,T;H^{2}(\Omega))$.

It is well known \cite[Theorem 2.3]{CarHerrMar18} that problem (\ref{1})
possesses a unique strong solution for any initial condition $u_{0}\in
H^{1}_{0}(\Omega).$ In addition, the corresponding semigroup $T_{\eta}
:\mathbb{R}^{+}\times H^{1}_{0}(\Omega)\rightarrow H^{1}_{0}(\Omega)$ has a global
attractor $\mathcal{A}_{\eta}$. This result was proved in \cite[Theorem
5.6]{CarHerrMar18} in the more general nonautonomous framework and the
autonomous setting is a particular case.

 Since $dim(\Omega)=1$, $H^{1}_{0}(\Omega)\subset L^{\infty}(\Omega)$. Then, $u\in L^{\infty}(0,T;H^{1}_{0}(\Omega))$ implies that $f(u)\in L^{2}(0,T;L^{2}(\Omega))$ and that $a(l(u))\in L^{\infty}(0,T)$. Therefore $u_{t}\in L^{2}(0,T;L^{2}(\Omega))$. \\
 As a consequence, we observe that if $u$ is a strong solution, then $\dfrac{du}{dt}\in L^{2}(0,T;L^{2}(\Omega))$ and  in view of \cite[p.102]{sellyou} we get that $$\dfrac{d}{dt}\| u\|^{2}_{H^{1}_{0}}=2(-\Delta u, u_{t}) \quad \text{ for a.a. t }$$
and $u\in C([0,T];H^{1}%
_{0}(\Omega))$. Hence, the initial condition makes sense.

\begin{theorem}
\label{conversolstrong}
Assume that (\ref{l})-(\ref{Diss2}) hold. Let $u_{0}^{j}\rightharpoonup u_{0}$  in $H^{1}_{0}(\Omega)$,
$\eta_{j}\rightarrow0$ as $j\rightarrow\infty$. Then the sequence of strong solutions $\{u_{\eta_{j}}($\textperiodcentered$)\}$ to problems (\ref{1})
converge to the solution $u($\textperiodcentered$)$ to problem (\ref{2})\ in    $C([\varepsilon,T];H^{1}_{0}(\Omega))$, where $0<\varepsilon<T$ is arbitrary. Moreover, if  $u_{0}^{j}\rightarrow u_{0}$ in $H^{1}_{0}(\Omega)$, then $$u_{\eta_{j}}\rightarrow u \text{ in } C([0,T];H^{1}_{0}(\Omega)).$$
\end{theorem}
\begin{pf}
Fix $T>0$. Repeating the same lines of Theorem \ref{R10}, we get that $$\{u_{\eta_{j}} \}\text{ is bounded in }  L^{2}(0,T;H^{1}_{0}(\Omega)) \cap L^{p}(0,T;L^{p}(\Omega))\cap C([0,T];L^{2}(\Omega))$$
    and 
    \begin{equation} 
    \label{refresh}
    a_{\eta_{j}}(l(u_{\eta_{j}}))\leq M \text{ for all } t\geq 0.
    \end{equation}
Now, multiplying the equation (\ref{1}) by $-\Delta u_{\eta_{j}}$ we get
\begin{equation*}
    \dfrac{1}{2}\dfrac{d}{dt}\|u_{\eta_{j}}\|^{2}_{H^{1}_{0}}+a(l(u_{\eta_{j}}))\|\Delta u_{\eta_{j}}\|^{2}_{L^{2}}=\lambda(f(u_{\eta_{j}}),-\Delta u_{\eta_{j}}), \quad \text{a. e. } t>0.
\end{equation*}
Using (\ref{a}) and (\ref{fderiv}) we have
\begin{equation*}
\dfrac{1}{2}\dfrac{d}{dt}\|u_{\eta_{j}}\|^{2}_{H^{1}_{0}}+m\|\Delta u_{\eta_{j}}\|^{2}_{L^{2}} \leq \lambda \rho \|u_{\eta_{j}}\|^{2}_{H^{1}_{0}} \quad \text{a. e. } t>0
\end{equation*}
and integrating the previous expression between $0$ and $t>0$ we conclude that
\begin{equation}
\label{aux1}
    \|u_{\eta_{j}}(t)\|^{2}_{H^{1}_{0}}+2m\int_{0}^{t}\|\Delta u_{\eta_{j}}(s)\|^{2}_{L^{2}}ds\leq 2\lambda \rho \int_{0}^{t}\|u_{\eta_{j}}(s)\|^{2}_{H^{1}_{0}}ds+\|u_{\eta_{j}}(0)\|^{2}_{H^{1}_{0}}.
\end{equation}
Therefore, using (\ref{Growth}), we have that
\begin{equation}
    \label{bounds}
    \{u_{\eta_{j}}\} \text{ is bounded in } L^{\infty}(0,T;H^{1}_{0}(\Omega))\cap L^{2}(0,T;H^{2}(\Omega))
\end{equation}
and
\begin{equation}
    \label{2dnbound}
   \left \{ \dfrac{d u_{\eta_{j}}}{dt}\right \} \text{ is bounded in } L^{2}(0,T;L^{2}(\Omega)).
\end{equation}
Also, in view of (\ref{refresh}), we get that
$$\{-a(l(u_{\eta_{j}}))\Delta u_{\eta_{j}}\} \text{ is bounded in } L^{2}(0,T;L^{2}(\Omega))$$
Using the embedding $H^{1}_{0}(\Omega) \subset L^{\infty}(\Omega)$, since $dim(\Omega)=1$, we obtain that 
$$\{u_{\eta_{j}}\} \text{ is bounded in } L^{\infty}(0,T;L^{\infty}(\Omega))$$
and then
$$\{f(u_{\eta_{j}}) \}\text{ is bounded in } L^{\infty}(0,T;L^{\infty}(\Omega)).$$
Therefore, there exists a subsequence $\{u_{\eta_{j}}\}$ (relabeled the same)  and a function $u\in L^{\infty}(0,T;H^{1}_{0}(\Omega))$ such that
\begin{align*}
u_{\eta_{j}} &  \overset{\ast}{\rightharpoonup} u \text{ in } L^{\infty}(0,T; H^{1}_{0}(\Omega)), \\
u_{\eta_{j}} & \rightharpoonup u \text{ in } L^{2}(0,T; H^{2}(\Omega)), \\
-a_{\eta_{j}}(l(u_{\eta_{j}})) \Delta u_{\eta_{j}} & \rightharpoonup -a_{0} \Delta u \text{ in } L^{2}(0,T; L^{2}(\Omega)).
\end{align*}
Recalling (\ref{bounds}) and (\ref{2dnbound}), the Aubin-Lions Lemma implies that 
$$u_{\eta_{j}}\rightarrow u \text{ in } L^{2}(0,T;H^{1}_{0}(\Omega)),$$
so $$u_{\eta_{j}}(t) \rightarrow u(t) \text{ in } H^{1}_{0}(\Omega), \textit{ a.e. } \text{on } (0,T).$$
Consequently, there exists a subsequence $\{u_{\eta_{j}}\}$ (relabeled the same), such that 
$$u_{\eta_{j}}(t,x)\rightarrow u(t,x),  \textit{ a.e. } \Omega \times (0,T).$$
Since $f$ is continuous, it follows that
$$f(u_{\eta_{j}}(t,x)) \rightarrow f(u(t,x)), \textit{ a.e. } \Omega \times (0,T).$$
Also, from the Dominated Convergence Theorem, it follows that 
$$f(u_{\eta_{j}}) \rightarrow f(u) \text{ in } L^{2}(0,T;L^{2}(\Omega)).$$
Therefore, we can pass to the limit to conclude that $u$ is a strong solution.

It remains to show that $u(0)=u_{0}$ which makes sense since $u\in C([0,T];H_{0}^{1}(\Omega))$, but this can be done as in Theorem \ref{R10}.

Finally, by a diagonal argument, the above convergences  are true for any $T>0$.

\textbf{Convergence in} $C([\varepsilon,T];H^{1}_{0}(\Omega)).$ Let $0<\varepsilon<T$ be arbitrary.
Multiplying again the equation (\ref{1}) (resp. (\ref{2})) by $-\Delta u_{\eta_{j}}$ (resp. $-\Delta u$) and integrating between $0\leq s<t\in [0,T]$ we obtain
$$\dfrac{1}{2}\|u_{\eta_j}(t)\|^{2}_{H^{1}_{0}}- \lambda \rho \int_{0}^{t}\|u_{\eta_{j}}(r)\|^{2}_{H^{1}_{0}}dr \leq  \dfrac{1}{2}\|u_{\eta_{j}}(s)\|^{2}_{H^{1}_{0}} -\lambda \rho \int_{0}^{s}\|u_{\eta_{j}}(r)\|^{2}_{H^{1}_{0}}dr. $$
Thus, it is possible to define the following continuous functions on $[0,T]:$
$$J_{\eta_{j}}(t)=\dfrac{1}{2} \|u_{\eta_{j}}(t)\|^{2}_{H^{1}_{0}}-\lambda \rho \int_{0}^{t}\|u_{\eta_{j}}(r)\|^{2}_{H^{1}_{0}} dr,$$
$$J(t)=\dfrac{1}{2} \|u(t)\|^{2}_{H^{1}_{0}}-\lambda \rho \int_{0}^{t}\|u(r)\|^{2}_{H^{1}_{0}} dr.$$
Observe that these functions are non-increasing on $[0,T]$ and by the previous convergences it follows that
$$J_{\eta_{j}}(t)\rightarrow J(t), \textit{ a.e. } t\in (0,T).$$ 

We shall prove that 
\begin{equation}\label{aux12}
u_{\eta_{j}}(t_{j})\rightarrow u(t) \text{ in } H^{1}_{0}(\Omega),
\end{equation}
if $t_{j} \rightarrow t \in [\varepsilon,T]$.
Firstly, thanks to the inequality
$$\|u_{\eta_{j}}(t_2)-u_{\eta_{j}}(t_1)\|^{2}_{L^{2}}=\left \| \int_{t_{1}}^{t_{2}}\dfrac{d}{dt}u_{\eta_{j}}(r) dr\right \|^{2}_{L^{2}} \leq \|\dfrac{d u_{\eta_{j}}}{dt}\|^{2}_{L^{2}} |t_{2}-t_{1}|, \text{ for all } t_{1}, t_{2} \in [0,T],$$
by (\ref{2dnbound}) and $H^{1}_{0}(\Omega) \subset \subset L^{2}(\Omega)$, the Ascoli-Arzel\`{a} theorem implies that 
$$u_{\eta_{j}} \rightarrow u \text{ in } C([0,T];L^{2}(\Omega)),$$
for all $T\geq 0$.
Therefore, we obtain from (\ref{aux1}) that 
\begin{equation}\label{pedro2}
u_{\eta_{j}}(t_{j}) \rightharpoonup u(t) \text{ in } H^{1}_{0}(\Omega),
\end{equation}
if $t_{j}\rightarrow t \geq \varepsilon$.
Hence, 
\begin{equation}
\label{aux2}
\liminf \|u_{\eta_{j}}(t_{j})\|^{2}_{H^{1}_{0}}\geq \|u(t)\|^{2}_{H^{1}_{0}}
\end{equation}

On the other hand, let consider $0<t_{m}<t$ such that $t_{m}\rightarrow t$ and 
$$J_{\eta_{j}}(t_{m})\rightarrow J(t_m) \text{ for all } m\geq 1.$$
For $j$ big enough, we have that $t_{j}\geq t_{m}$.
Then
$$
J_{\eta_{j}}(t_{j})-J(t)\leq J_{\eta_{j}}(t_{m})-J(t)\leq|J_{\eta_{j}}%
(t_{m})-J(t_{m})|+|J(t_{m})-J(t)|.
$$
For any $\varepsilon>0$, there exist $m(\varepsilon)$ and $N(\varepsilon) $
such that
$$
J_{\eta_{j}}(t_{j})-J(t)\leq\varepsilon\quad\text{ if }j\geq N(\varepsilon).
$$ 
Thus,
\begin{equation*}
\limsup J_{\eta_{j}}(t_{j})\leq J(t) .
\end{equation*}
It follows that
\begin{equation}
\label{aux3}
\limsup\Vert u_{\eta_{j}}(t_{j})\Vert_{H^{1}_{0}}^{2}\leq\Vert u(t)\Vert_{H^{1}_{0}}
^{2}.
\end{equation}
Finally, from (\ref{aux2}) and (\ref{aux3}), we find  that
$$\|u_{\eta_{j}}(t_{j})\|^{2}_{H^{1}_{0}} \rightarrow \|u(t)\|^{2}_{H^{1}_{0}} .$$
From this convergence and (\ref{pedro2}), we deduce (\ref{aux12}).

\textbf{Convergence in} $C([0,T];H^{1}_{0}(\Omega)).$ In case of $u_{0}^{j}\rightarrow u_{0}$ in $H^{1}_{0}(\Omega)$, the previous argument can be done with $t=t_{m}=0$ as well. Then we derive that
$$u_{\eta_{j}}\rightarrow u\text{ in } C([0,T]; H^{1}_{0}(\Omega)).$$

\end{pf}

\begin{theorem}
\label{concompltraj}
  Assume that (\ref{l})-(\ref{Diss2}) hold. Let $\eta_{j} \to 0$ as $j \to \infty$, and let
$\{\phi_{\eta_{j}}(\cdot)\}$ be a sequence
of bounded complete trajectories to problem~(\ref{1}). Then there exists a bounded
complete trajectory $\phi(\cdot)$ to problem~(\ref{2}) and a
subsequence $\{\phi_{\eta_{j_{m}}}(\cdot)\}$ such that
$$
\phi_{\eta_{j_{m}}} \to \phi 
\quad \text{in } C([-T,T]; H^{1}_{0}(\Omega)) 
\quad \text{for all } T > 0.
$$
\end{theorem}
    
\begin{pf}  \textbf{Step 1.} In view of Theorem \ref{BCTConverg}, step 1, there is an absorbing set $B_{0}$ in $L^{2}(\Omega)$. Let $k>0$ be such that $\|y\|_{L^{2}}\leq k  \text{ for all } y \in B_{0}$.
     Also, from Theorem \ref{BCTConverg}, step 2, we have that 
     \begin{equation*}\label{aux5}
     \|T_{\eta}(t+1,B)\|_{H^{1}_{0}}\leq k_{1} \quad  \text{ if } t \geq t_{0}(B),
     \end{equation*}
for an arbitrary bounded set $B$, where the constant $k_{1}>0$ does not depend on $\eta$.
Then, there exists $R>0$ such that the closed ball $B_{R}$ in $H^{1}_{0}(\Omega)$ centered at $0$ with radius $R$ is absorbing for $T_{\eta}$, $\eta \in [0,1]$. Then
$$\|y\|_{H^{1}_{0}}\leq R  \text{ for any  } y \in \bigcup_{\eta\in\lbrack0,1]}\mathcal{A}_{\eta}$$.

\textbf{Step 2. }Let $T>0$ and denote $u_{\eta _{j}}(\cdot) =\phi_{\eta_{j}}( -T-1 +\cdot) $, which is the unique solution to problem (1) with $u_{\eta
_{j}}(0)=\phi _{\eta _{j}}\left( -T-1\right) $. By step 1 we know that $%
\{u_{\eta _{j}}(0)\}$ is bounded in $H_{0}^{1}(\Omega )$. Hence, up to a
subsequence $u_{\eta _{j}}(0)\rightharpoonup u_{0}$ in $H_{0}^{1}(\Omega )$.
By Theorem 18 there is a subsequence such that%
$$
u_{\eta _{j}}\rightarrow u\text{ in }C([1,2T+1];H_{0}^{1}(\Omega )),
$$%
where $u$ is the unique solution to problem (\ref{2}) with $u(0)=u_{0}$. Hence,
putting $\phi _{1}(t)=u(t+T+1)$ we deduce that%
$$
\phi _{\eta _{j}}\rightarrow \phi _{1}\text{ in }C([-T,T];H_{0}^{1}(\Omega
)),
$$%
$$
\phi _{1}\left( t\right) =u(t+T+1)=T_{0}(t-s,u(T+1+s))=T_{0}(t-s,\phi
_{1}\left( s\right) )\ \forall t\geq s\geq -T.
$$%
Repetaing this argument for $2T,\ 3T$, etc. we obtain a sequence of
functions $\phi _{k}:[-kT,kT]\rightarrow H_{0}^{1}(\Omega )$ such that%
$$
\phi _{\eta _{j}}\rightarrow \phi _{k}\text{ in }C([-kT,kT];H_{0}^{1}(\Omega
)),
$$%
$$
\phi _{k}\left( t\right) =\phi _{k-1}\left( t\right) \text{ for }t\in
\lbrack -\left( k-1\right) T,\left( k-1\right) T],
$$%
$$
\phi _{k}\left( t\right) =T_{0}(t-s,\phi _{k}\left( s\right) )\ \forall
t\geq s\geq -kT.
$$%
Defining $\phi \left( t\right) $ as the common value of the functions $\phi
_{k}$ we obtain a map $\phi :\mathbb{R}\rightarrow H_{0}^{1}(\Omega )$ which
is a bounded complete trajectory of $T_{0}$ and%
$$
\phi _{\eta _{j}}\rightarrow \phi \text{ in }C([-kT,kT];H_{0}^{1}(\Omega )),%
\text{ for any }k\geq 1.
$$

\end{pf}

\begin{rmk}
    \label{aux13}
    Theorems \ref{conversolstrong} and \ref{concompltraj} remain true provided that 
    \begin{equation}\label{finalconverg}
    a_{\eta} \rightarrow a_{\eta_{0}},  \text{ for } \eta\rightarrow \eta_0 \in [0,1].
    \end{equation}
\end{rmk}
\begin{theorem}\label{distenH10}
Under conditions (\ref{l})-(\ref{Diss2}), it fulfills that
$dist_{H^{1}_{0}}(\mathcal{A}_{\eta},\mathcal{A}_{0})\rightarrow0$ as
$\eta\rightarrow0.$
\end{theorem}

\begin{pf}
By contradiction, let suppose that there exist $\delta>0$ and a sequence $y_{\eta_{j}}\in\mathcal{A}_{\eta_{j}}$ such that
$$
dist_{H^{1}_{0}}(y_{\eta_{j}},\mathcal{A}_{0})>\delta.
$$
Hence, as $y_{\eta_{j}}=u_{\eta_{j}}(0),$ where $u_{\eta
_{j}}$ is a bounded complete trajectory of problem (\ref{2}), in view of  Theorem \ref{concompltraj},  we obtain that up to a sequence
$\{u_{\eta_{j}}\}$ converges to a bounded complete trajectory $u$ of the problem
(\ref{2}) in the spaces $C([-T,T];H_{0}^{1}(\Omega))$ for every
$T>0$. Thus,
$u(t)\in\mathcal{A}_{0}$ for any $t\in\mathbb{R}$. Hence,
$$
y_{\eta_{j}}=u_{\eta_{j}}(0)\rightarrow u(0)\in\mathcal{A}_{0},
$$
which is a contradiction.
\end{pf}

\begin{lemma}
\label{ConvergMkH10}Let be the Morse sets $M_{k,\eta}$ defined in (\ref{FamilyInvariant}). Then 
\begin{equation}\label{pedro5}
 \sup_{1 \le k \le N} \left (dist_{H^{1}_{0}}(M_{k,\eta}, M_{k})
+ dist_{H^{1}_{0}}(M_{k}, M_{k,\eta}) \right) 
\xrightarrow[\eta \to 0]{} 0.
\end{equation}

\end{lemma}

\begin{pf}
We prove first that $dist_{H^{1}_{0}}(M_{k,\eta},M_{k})\underset{\eta
\rightarrow0}{\rightarrow}0$. By contradiction, assume that there are
$k$,\ $\varepsilon>0$ and sequences $\eta_{j}\rightarrow0$, $y_{j}\in
M_{k,\eta_{j}}$ such that
$$
dist_{H^{1}_{0}}(y_{j},M_{k})>\varepsilon.
$$
We observe that $y_{j}=\phi_{j}\left(  0\right)  $, where $\phi_{j}$ is a bounded complete trajectory of $T_{\eta_{j}}$. By Theorem \ref{concompltraj}, up to a subsequence,
$y_{j}\rightarrow y_{0}=\phi(0)$, where $\phi($\textperiodcentered$)$ is a
bounded complete trajectory of problem (\ref{2}). Since $\phi(t)\in U_{k}$,
for all $t\in\mathbb{R}$, the only possibility is that $\phi$ is identically
equal to either $v_{k}^{+}$ or $v_{k}^{-}$. Then $dist_{H^{1}_{0}}(y_{j},M_{k}%
)\rightarrow0$, which is a contradiction.

Second, Theorem \ref{FixedConverg} implies that $dist_{H^{1}_{0}}(M_{k},M_{k,\eta
})\underset{\eta\rightarrow0}{\rightarrow}0$.
\end{pf}

We will apply Theorem \ref{Robust} to our problem (\ref{1}) in the phase space $H^{1}_{0}(\Omega)$.

\begin{theorem}
\label{Robustness2}
Assume that conditions (\ref{l})-(\ref{Diss2}), (\ref{CondLambda}) and (\ref{finalconverg}) hold. Let us consider the disjoint family of isolated invariant sets $M_{\eta
}=\{M_{0,\eta},...,M_{N,\eta}\}$, where $M_{k,\eta}$ are defined in
(\ref{FamilyInvariant}). Then there is $\eta_{1}>0$ such that $T_{\eta}$ is
dynamically gradient with respect to $M_{\eta}$ for each $0<\eta\leq\eta_{1}$.
Also,
$$
\mathcal{A}_{\eta}=\cup_{k=0}^{N}W^{u}(M_{k,\eta}).
$$

\end{theorem}

\begin{pf}
Property 1 follows from Theorem \ref{concompltraj} and Remark \ref{aux13}. Also, we have seen in Section \ref{Setting} that $T_{0}$ is dynamically gradient with respect to the disjoint family of isolated invariant sets $M$ defined in (\ref{FamilyInvariantT0}), so property $2$ follows. Moreover, one gets property 3 from Lemma \ref{ConvergMkH10} and property 5 from Lemma \ref{MaximalInvMk}. Indeed, let $\tilde{U}_{k}=\{ y\in H^{1}_{0}(0,1) : dist_{H^{1}_{0}}(y,M_{k})\leq \delta/c\}$, where $c>0$ is the constant of the embedding $H^{1}_{0}(0,1)\subset L^{2}(0,1)$ and $\delta >0$ is the constant from the definition of the sets $U_{k}$. Since $\tilde{U}_{k}\subset U_{k}$ and by  Lemma \ref{MaximalInvMk} the sets $M_{k,\eta}$ are maximal invariant in $U_{k}$, we deduce that they are maximal invariant in $\tilde{U}_{k}$ as well.  Finally, property 4 follows from Theorem \ref{conversolstrong}
\end{pf}

\begin{rmk}
Throughout this work we have assumed that $N\in \mathbb{N}$. The case $N=0$
is trivial, as there is only one Morse set. Indeed, when $0<\lambda \leq
a_{0}\pi ^{2}$, $v_{0}=0$ is the only fixed point in the limit local problem
(\ref{2}) and $\mathcal{A}_{0}=M_{0}=\{0\}$. In this case, $M_{\eta
}=\{M_{0,\eta }\}$ and we deduce from Theorem \ref{Robustness2} and Lemma \ref%
{ConvergMkH10} that $\mathcal{A}_{\eta }=M_{0,\eta }$ and 
\[
dist_{H^{1}_0}(\mathcal{A}_{\eta },0)\rightarrow 0\text{ as }\eta \rightarrow 0%
\text{.}
\]
\end{rmk}

\bigskip

\textbf{Acknowledgments}

The authors have been supported by the Ministerio de Ciencia, Innovaci\'on y Universidades, AEI, and FEDER under grant PID-156228NB-I00; by the Generalitat Valenciana (Conselleria de Educaci\'on, Cultura, Universidades y Empleo) under grant CIAICO/2024/251; and by IMUS--Mar\'ia de Maeztu under grant CEX2024-001517-M (MICIU/AEI/10.13039/501100011033).

\end{document}